\documentclass[hidelinks,onefignum,onetabnum]{siamart251216}
\usepackage{amssymb,mathtools}
\usepackage{enumitem}
\setlist{topsep=1pt plus 1pt minus 1pt,itemsep=1.5pt plus 1pt minus 0.5pt,parsep=0pt,partopsep=0pt}
\usepackage{microtype}
\usepackage{needspace,booktabs}
\allowdisplaybreaks[2]
\AtBeginDocument{\everydisplay\expandafter{\the\everydisplay
  \displayindent=0pt\relax\displaywidth=\columnwidth\relax}}
\setlist[enumerate,1]{labelindent=\parindent,labelwidth=1.6em,labelsep=.35em,leftmargin=!,align=left}
\setlist[enumerate,2]{labelindent=-.8em,labelwidth=1.6em,labelsep=.35em,leftmargin=!,align=left}

\newsiamremark{assumption}{Assumption}
\crefname{assumption}{Assumption}{Assumptions}
\newsiamremark{example}{Example}
\newsiamremark{remark}{Remark}
\crefname{example}{Example}{Examples}
\crefname{remark}{Remark}{Remarks}

\newcommand{\R}{\mathbb R}
\newcommand{\E}{\mathbb E}
\newcommand{\Pp}{\mathbb P}
\newcommand{\Ff}{\mathbb F}
\newcommand{\cF}{\mathcal F}
\newcommand{\cP}{\mathcal P}
\newcommand{\cZ}{\mathcal Z}
\newcommand{\cV}{\mathcal V}
\newcommand{\cN}{\mathcal N}
\newcommand{\cW}{\mathcal W}
\newcommand{\cS}{\mathcal S}

\newcommand{\Vs}{\mathcal V_{*}}
\newcommand{\Zz}{\mathsf Z}
\newcommand{\tN}{\widetilde N}
\newcommand{\Ssym}{\mathbb S}

\newcommand{\rank}{\operatorname{rank}}

\DeclareMathOperator{\Ran}{Ran}
\DeclareMathOperator{\Span}{span}
\DeclareMathOperator{\diag}{diag}

\newcommand{\LP}[1]{L^2_{\cP}(\R^{#1})}
\newcommand{\LPnu}[1]{L^2_{\cP,\nu}(\R^{#1})}
\newcommand{\Stwo}[1]{\mathcal S^2(\R^{#1})}

\headers{Stochastic Singular Linear Systems with Jumps}{M. Li, P. Wang, and Z. Wu}

\title{Universal Well-Posedness and Optimal Control of Stochastic Singular Linear Systems with Jumps\thanks{\textbf{Funding:} This work was supported by the National Natural Science Foundation of China (Nos.\ 12521001, 11831010, and 62561160159), the National Key Research and Development Program of China (No.\ 2023YFA1009200), the Taishan Scholars Climbing Program of Shandong (No.\ TSPD20210302), the Fundamental and Interdisciplinary Disciplines Breakthrough Plan of the Ministry of Education of China (No.\ JYB2025XDXM114), and the National Natural Science Foundation of China/Research Grants Council Joint Research Scheme (No.\ N\_CityU165/25).}}

\author{Mengzhen Li\thanks{School of Mathematics, Shandong University, Jinan, 250100, China; Department of Mathematics, City University of Hong Kong, Hong Kong SAR, China (\email{mengzhli@cityu.edu.hk}).}
\and Pengxiang Wang\thanks{Mathematical Research Center, Shandong University, Jinan, 250100, China\newline (\email{202311956@mail.sdu.edu.cn}).}
\and Zhen Wu\thanks{Corresponding author. School of Mathematics, Shandong University, Jinan, 250100, China; State Key Laboratory of Cryptography and Digital Economy Security, Shandong University, Jinan, 250100, China (\email{wuzhen@sdu.edu.cn}).}}

\ifpdf
\hypersetup{
  pdftitle={Universal Well-Posedness and Optimal Control of Stochastic Singular Linear Systems with Jumps},
  pdfauthor={M. Li, P. Wang, and Z. Wu}
}
\fi

\begin{document}
\maketitle

\begin{abstract}
We study constant-coefficient stochastic singular linear systems
driven by Brownian motion and Poisson jumps, allowing a rectangular
leading matrix. Using consistency spaces, we characterize universal well-posedness
and give an explicit representation of the unique solution.
We also determine which initial values admit a solution for at least
one control. For each such initial value, we describe all controls that
admit a solution and all corresponding solutions. This description gives an equivalent control problem for a standard
SDE with jumps. We then derive a Pontryagin maximum principle for
the reduced problem. We also use this reduction to study indefinite
linear-quadratic control. We give linear matrix inequalities that
ensure a Riccati solution and a unique optimal solution on any
finite horizon. The Riccati solution gives explicit formulas for
the optimal feedback and value.
\end{abstract}



\section{Introduction}\label{sec:intro}

Stochastic singular linear systems combine stochastic dynamics with algebraic constraints. We study the following controlled system of this type, which has constant coefficients and is driven by Brownian motion and Poisson jumps.
\begin{equation}\label{eq:main}
\left\{
\begin{aligned}
Y_t={}&\xi+\int_0^t(Ax_s+Bu_s)\,ds+\int_0^t(Cx_s+Du_s)\,dW_s\\
&+\int_0^t\!\int_{\Zz}\big(F(z)x_s+G(z)u_s\big)\,\tN(ds,dz),\qquad 0\le t\le T,\\
Y={}&Ex\qquad dt\otimes d\Pp\text{-a.e.}
\end{aligned}
\right.
\end{equation}
Here, $m,n,r\in\mathbb N$, $x_t\in\R^n$ is the state and $u_t\in\R^r$ is the control. We use the $\R^m$-valued c\`adl\`ag process $Y$ to describe the evolution of $Ex$. The initial value $\xi\in\R^m$ is deterministic. The coefficients are deterministic and constant in time, with
\[
\begin{alignedat}{2}
&E,A,C\in\R^{m\times n}, &&\qquad B,D\in\R^{m\times r},\\
&F\in L^2_\nu(\Zz;\R^{m\times n}), &&\qquad G\in L^2_\nu(\Zz;\R^{m\times r}),
\end{alignedat}
\]
where $L^2_\nu$ denotes the space of functions that are square integrable
with respect to the measure $\nu$. 
When $E$ is singular or rectangular, the equation may have no solution or more than one solution for a given initial value and control. For a given initial value, we first investigate when the equation has
a unique solution for every predictable square-integrable control. We then determine which initial values $\xi$ admit at least one predictable square-integrable control $u$ for which \eqref{eq:main} has a solution. For each such initial value, we describe all controls for which the equation has a solution and all corresponding solutions $(x,Y)$. Finally, we use this
description to study the associated optimal control problems.
\par The study of deterministic singular systems can be traced back to Rosenbrock's work on the structure of linear systems \cite{Rosenbrock1974}. Early work on linear-quadratic (LQ) control problems includes that of Cobb \cite{Cobb1983}, Bender and Laub \cite{BenderLaub1987}, and Cheng et al.\ \cite{ChengHongZhang1988}. Dai \cite{Dai1989} systematically developed the theory of singular control systems, and Zhu et al.\ \cite{ZhuMaCheng2002} studied LQ control problems for nonregular singular systems. Berger and Trenn \cite{BergerTrenn2012,BergerTrenn2014} used Wong sequences, which are sequences of subspaces constructed recursively by taking images and preimages under the matrices $E$ and $A$, to study the structure and controllability of singular systems. For controlled systems with rectangular matrices, Petreczky and Zhuk \cite{PetreczkyZhuk2017} related the augmented Wong sequence to the representation of all solutions as outputs of ordinary linear systems and applied this representation to LQ control problems.
\par For stochastic singular systems, Alabert and Ferrante \cite{AlabertFerrante2006} studied linear systems with additive noise. Zhang and Xing \cite{ZhangXing2014} investigated stability, established sufficient conditions for well-posedness of uncontrolled systems, and studied finite- and infinite-horizon LQ control problems. Zhang et al.\ \cite{ZhangLinXue2017} established sufficient conditions for well-posedness when the diffusion term is independent of the control and studied finite-horizon LQ Pareto control problems. Lin et al.\ \cite{LinZhangZhang2018} considered the corresponding infinite-horizon Pareto problem. Mena et al.\ \cite{MenaPfurtschellerVoigt2022} studied discounted LQG control problems for stochastic singular systems. Li et al.\ \cite{LiNieWu2026} established necessary and sufficient conditions for well-posedness under strong regularity and studied the corresponding finite- and infinite-horizon LQ control problems. Sun and Xu \cite{SunXu2026} gave equivalent criteria for the existence and uniqueness of $L^p$-solutions to uncontrolled stochastic singular systems with time-varying coefficients.
\subsection*{Motivations} The stochastic singular systems discussed above are driven by Brownian motion. In applications, however, systems may also undergo sudden changes. This motivates us to extend the work of Li et al.\ \cite{LiNieWu2026} to singular systems driven by both Brownian motion and Poisson jumps. One aim is to establish necessary and sufficient conditions for the existence of a unique solution for every control at a prescribed initial value without the strong regularity assumption used in their analysis for $C\ne0$. Another is to extend their transformation of singular LQ control problems to general optimal control problems without further assumptions on the system coefficients.
\subsection*{Main contributions}
First, we use a generalized Wong sequence to construct a consistency space. Based on this space, we give necessary and sufficient conditions for \eqref{eq:main} to admit a solution for every control at a prescribed initial value. We also give necessary and sufficient conditions for \eqref{eq:main} to admit at most one solution for every initial value and control. Together, these results determine when \eqref{eq:main} has a unique solution for every control at the prescribed initial value. In that case, we give an explicit representation of the solution. Our results extend the well-posedness analysis of Li et al.\ \cite{LiNieWu2026} to systems with rectangular matrices and Poisson jumps and remove the strong regularity assumption used in their analysis for $C\ne0$.
\par Second, without further assumptions on the system coefficients, we combine the state and control variables and apply the same consistency space construction to the augmented matrices. We determine which initial values admit a solution for at least one control and give an explicit representation of all feasible triples. This extends the solution representation of Petreczky and Zhuk \cite{PetreczkyZhuk2017} from deterministic systems to stochastic singular systems with jumps and enables us to transform the original optimal control problem into an equivalent control problem for a standard SDE with jumps.
\par Finally, we derive a Pontryagin maximum principle for the reduced problem and give a sufficient condition for optimality under convexity. For the indefinite LQ problem, we establish sufficient linear matrix inequalities for the existence of a Riccati solution on any finite horizon and a unique optimal feasible triple, together with explicit feedback and value formulas.
\subsection*{Organization} The remainder of this manuscript is organized as follows.
Section~2 introduces the notation and defines solutions of the system.
Section~3 establishes the necessary and sufficient conditions for universal well-posedness and gives
an explicit representation of the unique solution. Section~4 describes all
feasible triples, reduces the optimal control problem to an equivalent
one, and derives a Pontryagin maximum principle. Section~5 studies
finite-horizon indefinite LQ control and uses Riccati equations to
obtain the optimal feedback and value.

\section{Setting and preliminaries}\label{sec:setting}

\subsection{Probability setting and notation}

Fix a horizon $T>0$.  Let $(\Omega,\cF,\Ff=(\cF_t)_{t\ge0},\Pp)$ be a complete filtered probability space satisfying the usual conditions.  Let $W$ be a one-dimensional $\Ff$-Brownian motion and $N$ an $\Ff$-Poisson random measure on $[0,\infty)\times\Zz$, independent of $W$, with intensity $dt\,\nu(dz)$, where $(\Zz,\cZ)$ is a standard Borel space and $\nu$ is a $\sigma$-finite measure on $\cZ$.  We write $\tN(dt,dz):=N(dt,dz)-dt\,\nu(dz)$.

We use $|\cdot|$ and $\|\cdot\|$ for the Euclidean and operator norms, respectively.  Let $\Ssym^d$ denote the space of symmetric $d\times d$ matrices.  For $M\in\Ssym^d$, $M\ge0$ and $M>0$ mean that $M$ is positive semidefinite and positive definite, respectively.  For a linear subspace $\mathsf M\subset\R^m$, let $\Pi_{\mathsf M}$ denote the orthogonal projection of $\R^m$ onto $\mathsf M$.
Gradients of real-valued functions are written as column vectors. $\cP$ denotes the predictable $\sigma$-field on $[0,T]\times\Omega$.  For $0\le s<T$ and $d\in\mathbb N$ let
\begin{itemize}[leftmargin=2em]
\item $L^2_\nu(\Zz;\R^d)$ be the space of $\cZ$-measurable functions $f:\Zz\to\R^d$ with $\int_\Zz|f|^2\,d\nu<\infty$ (with the operator norm for matrix-valued functions);
\item $L^2_{\cP}(s,T;\R^d)$ be the space of predictable $\R^d$-valued processes $f$ on $[s,T]$ with $\E\int_s^T |f_t|^2\,dt<\infty$, modulo $dt\otimes d\Pp$-null sets;
\item $L^2_{\cP,\nu}(s,T;\R^d)$ be the space of $\cP\otimes\cZ$-measurable functions $f:[s,T]\times\Omega\times\Zz\to\R^d$ with $\E\int_s^T\!\int_\Zz |f_t(z)|^2\nu(dz)\,dt<\infty$;
\item $\mathcal S^2(s,T;\R^d)$ be the space of adapted c\`adl\`ag processes $f$ on $[s,T]$ with values in $\R^d$ and $\E\sup_{s\le t\le T}|f_t|^2<\infty$.
\end{itemize}
For $s=0$ we write $\LP d$, $\LPnu d$ and $\Stwo d$. ``a.e.'' without further qualification refers to $dt\otimes d\Pp$ on $[0,T]\times\Omega$. For an adapted c\`adl\`ag process $f$, we set $f_{0-}:=f_0$.

\Needspace{4\baselineskip}
We first give several lemmas used throughout the paper.

\begin{lemma}\label{lem:orthogonal-projection}
If $U\in\R^{m\times d}$, $d\ge1$, has orthonormal columns, then
$UU^\top=\Pi_{\Ran U}$. Consequently, for any matrix $M$ with $m$ rows,
\[
\Ran M\subset\Ran U\quad\text{if and only if}\quad M=UU^\top M.
\]
\end{lemma}

\begin{lemma}\label{lem:cadlag-subspace}
Let $\mathsf S\subset\R^m$ be a closed linear subspace and let $Y$ be c\`adl\`ag on $[0,T]$.  If
$Y_t\in\mathsf S$ for $dt\otimes d\Pp$-a.e. $(t,\omega)$, then, outside one null set, $Y_t\in\mathsf S$ for any $t\in[0,T)$.  If in addition $\Delta Y_T:=Y_T-Y_{T-}=0$ a.s., then $Y_T\in\mathsf S$ as well.
\end{lemma}
\begin{proof}
By Fubini's theorem, almost surely $Y_t\in\mathsf S$ for Lebesgue-a.e. $t$.  Fix such a path and $t<T$.  If $Y_t\notin\mathsf S$, right continuity and closedness give an interval $[t,t+\varepsilon)$ on which the distance from $\mathsf S$ remains positive.  This contradicts the almost-everywhere property.  Thus $Y_t\in\mathsf S$ for all $t<T$.  The left limit gives $Y_{T-}\in\mathsf S$, and the last assertion follows when $Y_T=Y_{T-}$.
\end{proof}

The following lemma follows from the canonical decomposition of special semimartingales and the properties of stochastic integrals; see \cite[Chapter~I, Section~4 and Chapter~II, Section~1]{JacodShiryaev2003}.

\begin{lemma}\label{lem:integrals}
Let $d\in\mathbb N$ and let $Y$ be an $\R^d$-valued adapted c\`adl\`ag process of the form
\[
Y_t=Y_0+\int_0^t a_s\,ds+\int_0^t b_s\,dW_s
+\int_{(0,t]}\int_{\Zz}c_s(z)\,\tN(ds,dz),
\]
where
\[
a,b\in\LP d,\qquad c\in\LPnu d.
\]
Then the following assertions hold.
\begin{enumerate}[label=\textup{(\alph*)}]
\item For any deterministic $s\in(0,T]$, $Y_s-Y_{s-}=0$ a.s.
\item If $Y_t=0$ for all $t\in[0,T]$ a.s., then
\[
\begin{alignedat}{2}
&Y_0=0 &&\qquad\text{a.s.},\\
&a=b=0 &&\qquad dt\otimes d\Pp\text{-a.e.},\\
&c=0 &&\qquad dt\otimes d\Pp\otimes\nu\text{-a.e.}
\end{alignedat}
\]
\end{enumerate}
\end{lemma}

\subsection{Solution pairs}

We first give a precise definition of a solution of \eqref{eq:main}.

\begin{definition}\label{def:solution}
Given $\xi\in\R^m$ and $u\in\LP r$, a \emph{solution} of \eqref{eq:main} is a pair
\[
(x,Y)\in\LP n\times\Stwo m
\]
such that $Y=Ex$ a.e.\ and the integral equation in \eqref{eq:main} holds for all $t\in[0,T]$ a.s.

For given $(\xi,u)$, we say that \emph{uniqueness} holds if any two solutions $(x^1,Y^1)$ and $(x^2,Y^2)$ satisfy
\[
x^1=x^2\quad\text{a.e.},\qquad
Y_t^1=Y_t^2\quad\text{for all }t\in[0,T]\text{ a.s.}
\]
We say that \eqref{eq:main} has
\begin{enumerate}[label=\textup{(\roman*)}]
\item \emph{universal existence at $\xi\in\R^m$} if it admits at least one solution for every $u\in\LP r$;
\item \emph{universal uniqueness} if uniqueness holds for every $(\xi,u)\in\R^m\times\LP r$;
\item \emph{universal well-posedness at $\xi\in\R^m$} if it admits a unique solution for every $u\in\LP r$.
\end{enumerate}
\end{definition}

A solution with $\xi=0$ and $u=0$ is called a \emph{homogeneous solution}.  By linearity, the difference of two solutions for the same $(\xi,u)$ is a homogeneous solution, and the sum of a solution and a homogeneous solution is a solution for the same $(\xi,u)$.

\begin{remark}\label{rem:classical}
Let $m=n$ and $E$ invertible.  If $(x,Y)$ is a solution, put $X:=E^{-1}Y$.  Then $x=X=X_-$ a.e., so $x$ may be replaced by $X_-$ in \eqref{eq:main}, and $X$ is the c\`adl\`ag strong solution of
\[
\begin{aligned}
dX_t&=E^{-1}(AX_{t-}+Bu_t)\,dt+E^{-1}(CX_{t-}+Du_t)\,dW_t\\
&\quad+\int_\Zz E^{-1}\big(F(z)X_{t-}+G(z)u_t\big)\,\tN(dt,dz),\\
X_0&=E^{-1}\xi.
\end{aligned}
\]
Conversely, for the solution $X$ of this SDE, $(X_-,EX)$ is a solution of \eqref{eq:main}.  Thus \cref{def:solution} reduces to the classical notion, and $x$ is the predictable left-limit version of the state.
\end{remark}

\section{Universal well-posedness}\label{sec:wellposed}

In this section, we establish necessary and sufficient conditions for universal existence and uniqueness of \eqref{eq:main}.

\subsection{The consistency space}

To characterize the subspaces associated with solutions of \eqref{eq:main}, we introduce the following sequence.
Let $\cV_0:=\R^n$, and define
\begin{equation}\label{eq:Vrec}
\begin{aligned}
\cV_{j+1}:=\big\{v\in\cV_j:\ &Av\in E\cV_j,\ Cv\in E\cV_j,\\
&F(z)v\in E\cV_j\ \text{for $\nu$-a.e. } z\big\},\qquad j\ge0 .
\end{aligned}
\end{equation}
The sequence $(\cV_j)$ is an instance of the first generalized Wong sequence for pairs of matrix spaces \cite{IvanyosKarpinskiQiaoSantha2015}.
Each $\cV_j$ is a linear subspace, and $\cV_{j+1}\subset\cV_j$.  If $\cV_{j+1}=\cV_j$ for some $j$, then $\cV_{j+2}$ is defined from $\cV_{j+1}$ exactly as $\cV_{j+1}$ is defined from $\cV_j$, so $\cV_{j+2}=\cV_{j+1}$, and the sequence is constant from $j$ on.  Since every strict inclusion lowers the dimension, there is a smallest index $j_0\le n$ with $\cV_{j_0+1}=\cV_{j_0}$.  We set
\[
\Vs:=\cV_{j_0}=\bigcap_{j\ge0}\cV_j,\qquad h:=\dim\Vs.
\]
We call $\Vs$ the consistency space associated with $(E,A,C,F)$.
For a matrix $M$ with $m$ rows, $\Ran M\subset E\Vs$ if and only if $\Pi_{(E\Vs)^\perp}M=0$.

\begin{proposition}\label{prop:max}
$\Vs$ is the largest linear subspace $\cV\subset\R^n$ such that
\begin{equation}\label{eq:inv}
A\cV\subset E\cV,\qquad C\cV\subset E\cV,\qquad F(z)\cV\subset E\cV\ \text{ for $\nu$-a.e. } z .
\end{equation}
\end{proposition}

\begin{proof}
Since $\cV_{j_0+1}=\cV_{j_0}=\Vs$, definition \eqref{eq:Vrec} shows that $\Vs$ satisfies \eqref{eq:inv}.  Conversely, let $\cW$ satisfy \eqref{eq:inv}.  Since $\cV_0=\R^n$, $\cW\subset\cV_0$.  If $\cW\subset\cV_j$, then $A\cW,C\cW\subset E\cW\subset E\cV_j$ and $F(z)\cW\subset E\cV_j$ for $\nu$-a.e.\ $z$, so $\cW\subset\cV_{j+1}$.  By induction $\cW\subset\Vs$.
\end{proof}

The next lemma is the basic tool of this section.

\begin{lemma}\label{lem:projected}
Let $\cS\subset\R^n$ be a subspace and $L\in\R^{n\times r}$ satisfy $EL=0$.  Let $(x,Y)$ be a solution of \eqref{eq:main} for some $(\xi,u)$ such that $w:=x-Lu$ takes values in $\cS$ a.e.  Then $\xi\in E\cS$, a.s.\ $Y_t\in E\cS$ for all $t\in[0,T]$, and for a.e.\ $(t,\omega)$
\begin{equation}\label{eq:projected}
\begin{aligned}
&\Pi_{(E\cS)^\perp}[Aw_t+(B+AL)u_t]=0,\\
&\Pi_{(E\cS)^\perp}[Cw_t+(D+CL)u_t]=0,\\
&\Pi_{(E\cS)^\perp}[F(z)w_t+(G(z)+F(z)L)u_t]=0
\quad\nu\text{-a.e. }z.
\end{aligned}
\end{equation}
\end{lemma}

\begin{proof}
Since $EL=0$, we have $Y=Ex=Ew\in E\cS$ a.e. By \cref{lem:cadlag-subspace} and \cref{lem:integrals}(a), $Y_t\in E\cS$ for all $t\in[0,T]$ a.s. In particular, $\xi=Y_0\in E\cS$. Applying $\Pi_{(E\cS)^\perp}$ to \eqref{eq:main} gives
\[
\begin{aligned}
0={}&\int_0^t\Pi_{(E\cS)^\perp}(Ax_s+Bu_s)\,ds
+\int_0^t\Pi_{(E\cS)^\perp}(Cx_s+Du_s)\,dW_s\\
&+\int_0^t\!\int_{\Zz}\Pi_{(E\cS)^\perp}[F(z)x_s+G(z)u_s]\,\tN(ds,dz).
\end{aligned}
\]
By \cref{lem:integrals}(b) and Fubini's theorem, for a.e.\ $(t,\omega)$,
\[
\begin{aligned}
&\Pi_{(E\cS)^\perp}(Ax_t+Bu_t)=\Pi_{(E\cS)^\perp}(Cx_t+Du_t)=0,\\
&\Pi_{(E\cS)^\perp}[F(z)x_t+G(z)u_t]=0\quad\text{for }\nu\text{-a.e. }z.
\end{aligned}
\]
Substituting $x=w+Lu$ gives \eqref{eq:projected}.
\end{proof}

\begin{corollary}\label{cor:homogeneous}
Every homogeneous solution $(x,Y)$ satisfies $x\in\Vs$ a.e.\ and, a.s., $Y_t\in E\Vs$ for all $t\in[0,T]$.
\end{corollary}

\begin{proof}
We show by induction that $x\in\cV_j$ a.e.  The case $j=0$ holds since $\cV_0=\R^n$.  If it holds for $j$, \cref{lem:projected} with $\cS=\cV_j$, $L=0$ and $u=0$ gives $Ax_t,Cx_t\in E\cV_j$ and $F(z)x_t\in E\cV_j$ for $\nu$-a.e.\ $z$, for a.e.\ $(t,\omega)$.  Together with $x_t\in\cV_j$ this means $x_t\in\cV_{j+1}$.  For $j=j_0$ we obtain $x\in\Vs$ a.e., and \cref{lem:projected} with $\cS=\Vs$ gives the statement on $Y$.
\end{proof}

\subsection{Universal uniqueness}

To study uniqueness, we first establish a decomposition of $\Vs$ and construct solutions of \eqref{eq:main} in the following lemma.
Put $\cN:=\Vs\cap\ker E$.

\begin{lemma}\label{lem:construction}
Let $\cW:=\Vs\cap\cN^\perp$ and $g:=\dim E\Vs$.
\begin{enumerate}[label=\textup{(\alph*)}]
\item We have $\Vs=\cW\oplus\cN$, $\dim\cW=g$, and
$E|_{\cW}:\cW\to E\Vs$ is a linear bijection.
If $g\ge1$, then for any $U\in\R^{m\times g}$ whose columns form an orthonormal basis of $E\Vs$, there is a unique
$V\in\R^{n\times g}$ such that
\[
EV=U,\qquad \Ran V=\cW.
\]

\item Suppose that $\xi\in E\Vs$ and
$L\in\R^{n\times r}$ satisfies
\begin{equation}\label{L condition}
\begin{aligned}
&EL=0,\\
&\Pi_{(E\Vs)^\perp}(B+AL)=0,\\
&\Pi_{(E\Vs)^\perp}(D+CL)=0,\\
&\Pi_{(E\Vs)^\perp}\big(G(z)+F(z)L\big)=0
\quad\nu\text{-a.e. }z.
\end{aligned}
\end{equation}
Fix $u\in\LP r$ and any predictable $\cN$-valued process
$\kappa\in\LP n$.  If $g=0$, then
$(x,Y)=(\kappa+Lu,0)$ is a solution of \eqref{eq:main}.
If $g\ge1$, choose $U,V$ as in part~(a) and let $y\in\Stwo g$ be the unique solution of the linear jump SDE
\begin{equation}\label{eq:constructionSDE}
\begin{aligned}
y_t={}&U^\top\xi+\int_0^tU^\top\big[A(Vy_{s-}+\kappa_s)+(B+AL)u_s\big]\,ds\\
&+\int_0^tU^\top\big[C(Vy_{s-}+\kappa_s)+(D+CL)u_s\big]\,dW_s\\
&+\int_0^t\!\int_\Zz U^\top\big[F(z)(Vy_{s-}+\kappa_s)+(G(z)+F(z)L)u_s\big]\,\tN(ds,dz).
\end{aligned}
\end{equation}
Then
\[
 x=Vy_-+\kappa+Lu,\qquad Y=Uy
\]
is a solution of \eqref{eq:main}.
\end{enumerate}
\end{lemma}

\begin{proof}
(a) By the definitions of $\cW$ and $\cN$, we have $\Vs=\cW\oplus\cN$. If $w\in\cW$ and $Ew=0$, then $w\in\cW\cap\cN=\{0\}$.
Thus $E|_{\cW}$ is injective.
For any $v\in\Vs$, write $v=w+n$ with $w\in\cW$ and $n\in\cN$.
Since $En=0$, we have $Ev=Ew$. This gives $E\cW=E\Vs$.
Thus $E|_{\cW}$ is a bijection and
$\dim\cW=g$.  If $g\ge1$, define $V=(E|_{\cW})^{-1}U$.
Then
\[
EV=U,\qquad \Ran V=(E|_{\cW})^{-1}\Ran U=\cW.
\]
If $V'$ also satisfies these conditions, then
\[
E(V'-V)=0,\qquad
\Ran(V'-V)\subset\cW\cap\ker E=\{0\},
\]
thus $V'=V$.

(b) If $g=0$, then $E\Vs=\{0\}$ and $\xi=0$. Set $x=\kappa+Lu$.
By \eqref{eq:inv} and \eqref{L condition}, $(x,0)$ solves
\eqref{eq:main}.
Assume $g\ge 1$. By standard well-posedness results for
linear SDEs with jumps (see \cite[\S~6.2]{Applebaum2009}),
\eqref{eq:constructionSDE} has a unique solution $y\in\Stwo g$.
\par Define $x$ and $Y$ as in part~(b). Since $EV=U$, $E\kappa=0$, and $EL=0$, we have $Ex=Uy_-=Uy=Y$ $dt\otimes d\Pp$-a.e.
By \cref{lem:orthogonal-projection}, $UU^\top=\Pi_{E\Vs}$.
Since $\xi\in E\Vs$, we have $Y_0=UU^\top\xi=\xi$.
Finally, $Vy_-+\kappa\in\Vs$, and hence \eqref{eq:inv} and
\eqref{L condition} give
\[
\begin{aligned}
&Ax+Bu=A(Vy_-+\kappa)+(B+AL)u\in E\Vs,\\
&Cx+Du=C(Vy_-+\kappa)+(D+CL)u\in E\Vs,\\
&F(z)x+G(z)u=F(z)(Vy_-+\kappa)+(G(z)+F(z)L)u\in E\Vs
\quad\nu\text{-a.e. }z.
\end{aligned}
\]
Multiplying \eqref{eq:constructionSDE} by $U$ and using
$UU^\top=\Pi_{E\Vs}$, we see that $(x,Y)$ solves \eqref{eq:main}.
\end{proof}

We next show that universal uniqueness depends only on $(E,A,C,F)$.
\begin{proposition}\label{prop:uniqueness}
The following are equivalent:
\begin{enumerate}[label=\textup{(\alph*)}]
\item $\Vs\cap\ker E=\{0\}$;
\item the only homogeneous solution of \eqref{eq:main} is $(x,Y)=(0,0)$;
\item universal uniqueness holds.
\end{enumerate}
If $\Vs\cap\ker E\ne\{0\}$, then for any fixed $(\xi,u)$,
\eqref{eq:main} has infinitely many solutions whenever it has a solution.
\end{proposition}

\begin{proof}
By linearity, (b) and (c) are equivalent, so it suffices to show that (a) and (b) are equivalent.
\par (a)$\Rightarrow$(b). Assume $\cN=\{0\}$ and let $(x,Y)$ be a homogeneous solution. By \cref{cor:homogeneous}, $x\in\Vs$ a.e.\ and $Y_t\in E\Vs$ for any $t$, a.s. If $\Vs=\{0\}$, then $(x,Y)=(0,0)$. Otherwise, $\cW=\Vs$ and $g=h\ge 1$. Choose $U,V$ as in
\cref{lem:construction}(a) and set $\eta=U^\top Y\in\Stwo h$. By \cref{lem:orthogonal-projection},
$Y=U\eta$. We have $Ex=EV\eta_-$ a.e., and $x=V\eta_-$ a.e. Applying $U^\top$ to \eqref{eq:main} with $\xi=0$, $u=0$, and
$x=V\eta_-$ gives
\[
\eta_t=\int_0^t U^\top AV\eta_{s-}\,ds
+\int_0^t U^\top CV\eta_{s-}\,dW_s
+\int_0^t\!\int_\Zz U^\top F(z)V\eta_{s-}\,\tN(ds,dz).
\]
By uniqueness for linear SDEs with jumps, $\eta=0$.
Hence $Y=0$ and $x=0$ a.e.
\par (b)$\Rightarrow$(a). Suppose $\cN\ne\{0\}$. Consider the
homogeneous equation for \eqref{eq:main} with $B=D=0$ and
$G=0$. Its consistency space is $\Vs$. For each $k\in\cN$,
apply \cref{lem:construction}(b) to this equation with $\xi=0$, $u=0$, $L=0$,
and $\kappa_t=k$. The resulting solution $(x^{(k)},Y^{(k)})$
satisfies
\begin{equation*}
\left\{
\begin{aligned}
&Y_t^{(k)}=\int_0^t Ax_s^{(k)}\,ds+\int_0^t Cx_s^{(k)}\,dW_s\\
&\hphantom{Y_t^{(k)}={}}+\int_0^t\int_{\Zz} F(z)x_s^{(k)}\,\tN(ds,dz),\qquad 0\le t\le T,\\
&Y_t^{(k)}=Ex_t^{(k)}\qquad dt\otimes d\Pp\text{-a.e.}
\end{aligned}
\right.
\end{equation*}
Therefore, $x^{(k)}-k\in\cW=\Vs\cap\cN^\perp$ a.e.
Thus, if $k\ne k'$, then
\[
\big\langle x^{(k)}-x^{(k')},k-k'\big\rangle
=|k-k'|^2>0\quad\text{a.e.}
\]
It follows that (b) fails. This proves (b)$\Rightarrow$(a). Moreover, since $u=0$, each $(x^{(k)},Y^{(k)})$ is also a homogeneous solution of \eqref{eq:main}; thus, whenever \eqref{eq:main} admits a solution $(x,Y)$ for $(\xi,u)$, the pairs $(x+x^{(k)},Y+Y^{(k)})$ ($k\in\cN$) give infinitely many distinct solutions.
\end{proof}

\subsection{Universal existence}

We now show that the conditions in \cref{lem:construction}(b) are necessary for universal existence.

\begin{proposition}\label{prop:necessity}
Fix $\xi\in\R^m$ and assume that \eqref{eq:main} has universal existence at $\xi$. Then $\xi\in E\Vs$, and there exists
$L\in\R^{n\times r}$ satisfying \eqref{L condition}.
Moreover, for every $u\in\LP r$ and corresponding solution
$(x,Y)$, we have $x-Lu\in\Vs$ a.e.
\end{proposition}

\begin{proof}
First consider the case $j_0=0$. Then $\Vs=\R^n$, and
\eqref{eq:inv} gives
\[
\Pi_{(E\Vs)^\perp}A=\Pi_{(E\Vs)^\perp}C=0,
\qquad
\Pi_{(E\Vs)^\perp}F(z)=0\quad\nu\text{-a.e. }z.
\]
Let $e_1,\ldots,e_r$ be the standard orthonormal basis of $\R^r$. For any constant
control $u=e_i$, apply \cref{lem:projected} with $\cS=\Vs$
and $L=0$. This gives $\xi\in E\Vs$ and
\[
\Pi_{(E\Vs)^\perp}Be_i=\Pi_{(E\Vs)^\perp}De_i=0,
\qquad
\Pi_{(E\Vs)^\perp}G(z)e_i=0\quad\nu\text{-a.e. }z,
\]
Hence $L=0$ satisfies \eqref{L condition}.

Assume $j_0\ge1$.  We construct $L_j\in\R^{n\times r}$,
$0\le j\le j_0$, by induction so that
\[
EL_j=0,\qquad x-L_ju\in\cV_j\quad\text{a.e.}
\]
for any $u\in\LP r$ and corresponding solution $(x,Y)$.
Take $L_0=0$. Set
$\mathcal X:=\R^m\times\R^m\times L^2_\nu(\Zz;\R^m)$.
For $0\le j<j_0$, define the linear maps
$\Gamma_j:\cV_j\to\mathcal X$ and
$\Delta_j:\R^r\to\mathcal X$ by
\[
\begin{aligned}
&\Gamma_jv:=\big(\Pi_{(E\cV_j)^\perp}Av,
\Pi_{(E\cV_j)^\perp}Cv,\ \Pi_{(E\cV_j)^\perp}F(\cdot)v\big),\\[2pt]
&\Delta_jw:=\big(\Pi_{(E\cV_j)^\perp}(B+AL_j)w,
\Pi_{(E\cV_j)^\perp}(D+CL_j)w,
\Pi_{(E\cV_j)^\perp}(G(\cdot)+F(\cdot)L_j)w\big).
\end{aligned}
\]
By \eqref{eq:Vrec}, 
\begin{equation}\label{eq:kerGamma}
\ker\Gamma_j=\cV_{j+1}.
\end{equation}
By \cref{lem:projected},
\begin{equation}\label{eq:GammaDelta}
\Gamma_j(x_t-L_ju_t)+\Delta_ju_t=0
\quad\text{in }\mathcal X,\ \text{for a.e. }(t,\omega).
\end{equation}
By universal existence and \eqref{eq:GammaDelta} with $u=e_i$,
we have $-\Delta_je_i\in\Ran\Gamma_j$.
Choose $k_i\in\cV_j$ such that
$\Gamma_jk_i=-\Delta_je_i$, and set
\[
\widehat K_j:=(k_1,\ldots,k_r)\in\R^{n\times r},
\qquad \Gamma_j\widehat K_j=-\Delta_j.
\]
For every $u\in\LP r$ and corresponding solution $(x,Y)$, \eqref{eq:kerGamma} and \eqref{eq:GammaDelta} give
\begingroup
\begin{equation}\label{eq:Khat}
x-(L_j+\widehat K_j)u\in\cV_{j+1}\quad\text{a.e.}
\end{equation}
\endgroup
Fix $s\in(0,T)$ and let $(x,Y)$ be a solution for
$u_t=e_i\mathbf1_{(s,T]}(t)$. By \eqref{eq:Khat} and $EL_j=0$,
\[
\begin{alignedat}{2}
&Y_t\in E\cV_{j+1}&&\qquad\text{a.e. on }(0,s)\times\Omega,\\
&Y_t-E\widehat K_je_i\in E\cV_{j+1}&&\qquad\text{a.e. on }(s,T)\times\Omega.
\end{alignedat}
\]
By Fubini's theorem, the c\`adl\`ag property of $Y$, and
\cref{lem:integrals}(a),
\[
Y_{s-}\in E\cV_{j+1},\qquad
Y_s-E\widehat K_je_i\in E\cV_{j+1},\qquad
Y_s=Y_{s-}\quad\text{a.s.}
\]
Hence $E\widehat K_je_i\in E\cV_{j+1}$. Repeating this for 
$i=1,\ldots,r$ gives $K'_j\in\R^{n\times r}$ such that
$\Ran K'_j\subset\cV_{j+1}$, $
EK'_j=E\widehat K_j.$
Set $L_{j+1}:=L_j+\widehat K_j-K'_j$.  Then
\[
\begin{aligned}
&EL_{j+1}=0,\\
&x-L_{j+1}u=\big(x-(L_j+\widehat K_j)u\big)+K'_ju
\in\cV_{j+1}\quad\text{a.e.}
\end{aligned}
\]
This completes the induction.
\par Set $L:=L_{j_0}$. Then $EL=0$ and $x-Lu\in\Vs$ a.e.
Applying \cref{lem:projected} with $\cS=\Vs$ gives
$\xi\in E\Vs$. By \eqref{eq:inv},
\[
\begin{aligned}
&\Pi_{(E\Vs)^\perp}(B+AL)u_t=0,\\
&\Pi_{(E\Vs)^\perp}(D+CL)u_t=0,\\
&\Pi_{(E\Vs)^\perp}(G(z)+F(z)L)u_t=0
\quad\nu\text{-a.e. }z,
\end{aligned}
\]
for a.e. $(t,\omega)$.  Choosing the constant controls
$u=e_i$ proves \eqref{L condition}.
\end{proof}

\subsection{Universal well-posedness and solution representation}

Combining the preceding results, we obtain the following theorem.

\begin{theorem}\label{thm:main}
Fix $\xi\in\R^m$.
\begin{enumerate}[label=\textup{(\alph*)}]
\item Universal existence at $\xi$ holds if and only if $\xi\in E\Vs$ and there is $L\in\R^{n\times r}$ satisfying \eqref{L condition}, that is,
\[
EL=0,\qquad \Ran(B+AL)\subset E\Vs,\qquad \Ran(D+CL)\subset E\Vs,
\]
and $\Ran(G(z)+F(z)L)\subset E\Vs$ for $\nu$-a.e.\ $z$.
\item Universal uniqueness holds if and only if $\Vs\cap\ker E=\{0\}$. If $\Vs\cap\ker E\ne\{0\}$, then for any fixed $(\xi,u)$, existence of a solution implies the existence of infinitely many solutions.
\item Universal well-posedness at $\xi$ holds if and only if
\begin{align}
&\Vs\cap\ker E=\{0\},\label{eq:W1}\\
&\xi\in E\Vs,\label{eq:W2}\\
&\text{there is } L\in\R^{n\times r} \text{ satisfying \eqref{L condition}}.\label{eq:W3}
\end{align}
\item Assume \eqref{eq:W1}-\eqref{eq:W3}.  If $h=0$, then $\xi=0$. For every $u\in\LP r$, the unique solution is $x=Lu$, $Y\equiv0$.  If $h\ge1$, choose $U\in\R^{m\times h}$ whose columns form an orthonormal basis of $E\Vs$. Let $V\in\R^{n\times h}$ be the unique matrix satisfying $\Ran V=\Vs$ and $EV=U$. Define
\begin{equation}\label{eq:redcoeff}
\begin{alignedat}{2}
A_*&:=U^\top AV, &\qquad B_*&:=U^\top(B+AL),\\
C_*&:=U^\top CV, &D_*&:=U^\top(D+CL),\\
F_*(z)&:=U^\top F(z)V, &G_*(z)&:=U^\top\big(G(z)+F(z)L\big).
\end{alignedat}
\end{equation}
For each $u\in\LP r$, let $y\in\Stwo h$ be the unique solution of
\begin{equation}\label{eq:redSDE}
\begin{aligned}
y_t={}&U^\top\xi+\int_0^t(A_*y_{s-}+B_*u_s)\,ds+\int_0^t(C_*y_{s-}+D_*u_s)\,dW_s\\
&+\int_0^t\!\int_\Zz\big(F_*(z)y_{s-}+G_*(z)u_s\big)\,\tN(ds,dz).
\end{aligned}
\end{equation}
Then the unique solution of \eqref{eq:main} is
\begin{equation}\label{eq:representation}
x_t=Vy_{t-}+Lu_t\ \ \text{a.e.},\qquad Y_t=Uy_t,
\end{equation}
and $y=U^\top Y$.
\end{enumerate}
\end{theorem}

\begin{proof}
(a) Necessity follows from \cref{prop:necessity}. Conversely, if $\xi\in E\Vs$ and $L$ satisfies \eqref{L condition}, then \cref{lem:construction}(b) with $\kappa=0$ gives a solution for every $u\in\LP r$.

(b) is \cref{prop:uniqueness}.

(c) Suppose that universal well-posedness at $\xi$ holds. By (a), we have $\xi\in E\Vs$ and there exists $L\in\R^{n\times r}$ satisfying \eqref{L condition}. Since \eqref{eq:main} has a unique solution for $u=0$, (b) implies that $\Vs\cap\ker E=\{0\}$. Conversely, universal well-posedness at $\xi$ follows from (a) and (b).

(d) By \eqref{eq:W1}-\eqref{eq:W3}, $\cN=\{0\}$, $\cW=\Vs$, and $\xi\in E\Vs$. Thus we can apply \cref{lem:construction}(b) with $L$ from \eqref{eq:W3} and $\kappa=0$. If $h=0$, we obtain $x=Lu$ and $Y\equiv0$. If $h\ge1$, then $g=h$, and the lemma gives \eqref{eq:redSDE} and \eqref{eq:representation}. Moreover, $U^\top Y=U^\top Uy=y$. Uniqueness follows from (b).
\end{proof}

\begin{remark}\label{rem:structure}
For $h\ge1$, the formula $x=Vy_-+Lu$ in \eqref{eq:representation} separates the state into the part $Vy_-$ determined by the SDE \eqref{eq:redSDE} and the algebraic part $Lu$ determined by the control. They belong to $\Vs$ and $\ker E$, respectively, and are uniquely determined because $\Vs\cap\ker E=\{0\}$. If $m=n$ and $E$ is invertible, then $\Vs=\R^n$ and $L=0$, so \cref{thm:main}(d) reduces to Remark~\ref{rem:classical}.
\end{remark}

The representation \eqref{eq:representation} gives the following estimate for $x$ and $Y$.

\begin{corollary}\label{cor:estimate}
Under \eqref{eq:W1}-\eqref{eq:W3}, there is a constant $K_T$, depending only on $T$ and the coefficients, such that for every $u\in\LP r$ the solution of \eqref{eq:main} satisfies
\[
\E\sup_{0\le t\le T}|Y_t|^2+\E\int_0^T|x_t|^2\,dt\le K_T\Big(|\xi|^2+\E\int_0^T|u_t|^2\,dt\Big).
\]
\end{corollary}

\begin{proof}
For $h=0$, the result follows from $\xi=0$, $Y=0$, and $x=Lu$. For $h\ge1$, the orthonormality of the columns of $U$ gives $|Y_t|=|y_t|$. The standard $\mathcal S^2$ estimate for \eqref{eq:redSDE} yields $\E\sup_{0\le t\le T}|y_t|^2\le C(|\xi|^2+\E\int_0^T|u_t|^2dt)$, where $C$ depends only on $T$ and the coefficients. Since $|x_t|^2\le2\|V\|^2|y_{t-}|^2+2\|L\|^2|u_t|^2$, the stated estimate follows.
\end{proof}

\subsection{\texorpdfstring{A special case and examples}{Universal well-posedness in the Brownian case with C=0}}\label{subsec:block}

In certain cases, \cref{thm:main}(c) yields explicit matrix conditions. We consider the Brownian case $m=n$ and $C=F=G=0$. Write
$\widetilde x=N_1^{-1}x$, $\widetilde Y=M_1Y$, $\widetilde\xi=M_1\xi$, and
\[
\begin{alignedat}{2}
\widetilde E&=M_1EN_1, &\qquad \widetilde A&=M_1AN_1,\\
\widetilde B&=M_1B, & \widetilde D&=M_1D
\end{alignedat}
\]
for invertible real matrices $M_1,N_1$.
For $j\ge0$, set $\widetilde{\mathcal V}_j:=N_1^{-1}\cV_j$ and
$\widetilde\Vs:=N_1^{-1}\Vs$.
The subspaces $\widetilde{\mathcal V}_j$ satisfy \eqref{eq:Vrec} with $(E,A,C,F)$ replaced by $(\widetilde E,\widetilde A,0,0)$.

The following corollary recovers the matrix conditions of Li et al. \cite{LiNieWu2026} without a separate well-posedness analysis of the block equations.

\begin{corollary}\label{cor:LiNieWu}
Assume $m=n$, $C=F=G=0$, and $E$ is singular, and put $h=\dim\Vs$.
Universal well-posedness at $\xi$ holds if and only if one of the following holds:
\begin{enumerate}[label=\textup{(\alph*)}]
\item $1\le h<n$, and there exist invertible $M_1,N_1$ such that
\[
\begin{alignedat}{2}
\widetilde E&=\diag(I_h,N_{\rm nil}), &\qquad
\widetilde A&=\diag(A_1,I_{n-h}),\\
\widetilde B&=\binom{B_1}{B_2}, &
\widetilde D&=\binom{D_1}{0},
\end{alignedat}
\]
where $N_{\rm nil}$ is nilpotent and
\begin{equation}\label{eq:BrownianC0}
N_{\rm nil}B_2=0,\qquad \widetilde\xi=\binom\eta0
\quad\text{for some }\eta\in\R^h.
\end{equation}
\item $h=0$, and there exist invertible $M_1,N_1$ such that
\[
\widetilde E=N_{\rm nil},\quad \widetilde A=I_n,\quad
N_{\rm nil}\widetilde B=0,\quad \widetilde D=0,\quad\widetilde\xi=0,
\]
where $N_{\rm nil}$ is nilpotent.
\end{enumerate}
In case \textup{(a)}, write $\widetilde x=(\widetilde x_1^\top,\widetilde x_2^\top)^\top$, where $\widetilde x_1\in\R^h$ and $\widetilde x_2\in\R^{n-h}$, and let $X$ be the continuous solution of
\begin{equation}\label{eq:LiC0Reduction}
dX_t=(A_1X_t+B_1u_t)\,dt+D_1u_t\,dW_t,\qquad X_0=\eta.
\end{equation}
Then $\widetilde x_1=X$ and $\widetilde x_2=-B_2u$ a.e., with
$\widetilde Y=(X^\top,0^\top)^\top$.
In case \textup{(b)}, the solution is
$\widetilde x=-\widetilde B u$, $\widetilde Y\equiv0$.
\end{corollary}

\begin{proof}
Suppose universal well-posedness at $\xi$ holds.
By \cref{thm:main}(c), $E|_{\Vs}$ is injective and
$A\Vs\subset E\Vs$. Thus $h\le\rank E<n$, and there is a
linear map $A_{\Vs}:\Vs\to\Vs$ satisfying $Av=EA_{\Vs}v$ for $v\in\Vs$.
Choose $\lambda\in\R$ such that $\lambda I-A_{\Vs}$ is invertible.
If $(\lambda E-A)v=0$, then
$A\Span\{v\}\subset E\Span\{v\}$, and hence $v\in\Vs$ by
\cref{prop:max}. Consequently,
$E(\lambda I-A_{\Vs})v=0$, so $v=0$.
Therefore $\lambda E-A$ is invertible.

By \cite[Theorem~2.6]{BergerIlchmannTrenn2012}, there are
invertible $M_1,N_1$ for which
\[
\widetilde E=\diag(I_h,N_{\rm nil}),\qquad
\widetilde A=\diag(A_1,I_{n-h}),
\]
where $N_{\rm nil}$ is nilpotent. For any such $M_1,N_1$, recursion
\eqref{eq:Vrec} gives
\[
\widetilde{\mathcal V}_j=\R^h\times\Ran N_{\rm nil}^j,
\qquad \widetilde\Vs=\R^h\times\{0\}.
\]
Let $L$ satisfy \eqref{L condition} and set $\widetilde L=N_1^{-1}L$.
If $h=0$, then $\widetilde\Vs=\{0\}$, and \cref{thm:main}(c) gives
\[
\widetilde\xi=0,\qquad \widetilde D=0,\qquad
N_{\rm nil}\widetilde L=0,\qquad \widetilde B+\widetilde L=0.
\]
Hence $N_{\rm nil}\widetilde B=0$, which proves \textup{(b)}.

If $1\le h<n$, write
\[
\widetilde B=\binom{B_1}{B_2},\quad
\widetilde D=\binom{D_1}{D_2},\quad
\widetilde\xi=\binom{\widetilde\xi_1}{\widetilde\xi_2},\quad
\widetilde L=\binom{L_1}{L_2}.
\]
Since $\widetilde E\widetilde\Vs=\R^h\times\{0\}$,
the conditions of \cref{thm:main}(c) imply
\[
L_1=0,\qquad N_{\rm nil}L_2=0,\qquad
B_2+L_2=0,\qquad D_2=0,\qquad \widetilde\xi_2=0.
\]
Thus $N_{\rm nil}B_2=0$, which proves \textup{(a)} with $\eta=\widetilde\xi_1$.

Conversely, suppose that \textup{(a)} holds. By the above computation,
\[
\widetilde\Vs\cap\ker\widetilde E=\{0\},\qquad
\widetilde\xi\in\widetilde E\widetilde\Vs.
\]
Taking $\widetilde L=\binom{0}{-B_2}$, we have
\[
\widetilde E\widetilde L=0,\qquad
\widetilde B+\widetilde A\widetilde L=\binom{B_1}{0},\qquad
\widetilde D=\binom{D_1}{0}.
\]
Hence universal well-posedness at $\xi$ follows from \cref{thm:main}(c).
Moreover, applying \cref{thm:main}(d) to the transformed system with
$U=V=\binom{I_h}{0}$ and noting that $X$ is continuous, we obtain the
solution representation in \textup{(a)}.
The sufficiency and the solution representation in \textup{(b)} follow
similarly from \cref{thm:main}(c)-(d) with $\widetilde\Vs=\{0\}$ and
$\widetilde L=-\widetilde B$.
\end{proof}

\begin{remark}\label{ex:mixed}
The following example from Li et al. \cite{LiNieWu2026} does not satisfy the strong-regularity condition required by their well-posedness theorem, but is covered by \cref{thm:main}(c). For $F=G=0$ and $\xi=0$, the coefficients are
\begingroup
\[
\begin{gathered}
E=\begin{pmatrix}0&0&0\\0&0&1\\0&0&0\end{pmatrix},\qquad
A=\begin{pmatrix}0&0&0\\0&1&0\\0&0&1\end{pmatrix},\\[3pt]
B=\begin{pmatrix}0\\1\\0\end{pmatrix},\qquad C=I_3,\qquad
D=\begin{pmatrix}1\\1\\0\end{pmatrix}.
\end{gathered}
\]
\endgroup
Here \eqref{eq:Vrec} and \eqref{L condition} give
\[
\cV_1=\Span\{e_2\},\qquad
\Vs=\cV_2=\{0\},\qquad
L=\begin{pmatrix}-1\\-1\\0\end{pmatrix},
\]
with
\[
EL=0,\qquad B+AL=0,\qquad D+CL=0.
\]
By \cref{thm:main}(c), universal well-posedness holds at $\xi=0$. For every $u\in\LP r$, the unique solution is
\[
x_t=\begin{pmatrix}-u_t\\-u_t\\0\end{pmatrix}
\quad dt\otimes d\Pp\text{-a.e.},\qquad Y_t=0\quad(0\le t\le T).
\]
\[\det(\lambda E-A)=0,\qquad \forall\lambda\in\R.\]
\end{remark}

The following example illustrates that the failure of the conditions for universal existence may lead to the nonexistence of a solution for some controls.

\begin{example}\label{ex:forcingfail}
Let $\Zz=\{z_0\}$, $\nu(\{z_0\})=1$, and
$J_t:=N((0,t]\times\{z_0\})$. Take
\[
E=\diag(1,0),\quad A=\diag(0,1),\quad
B=C=D=F=0,\quad G(z_0)=e_2,\quad \xi=0.
\]
Then $\Vs=\Span\{e_1\}$ and
\[
\Ran G(z_0)=\Span\{e_2\}\not\subset E\Vs=\Span\{e_1\}.
\]
For $u=0$, the unique solution is $x=0$, $Y\equiv0$.
For $u_t\equiv1$, the identity $Y=Ex$ a.e. and
\cref{lem:cadlag-subspace} and \cref{lem:integrals}(a) give $Y_{2,t}=0$
for all $t\in[0,T]$, a.s. The second component of \eqref{eq:main}
would then satisfy
\[
0=\int_0^t x_{2,s}\,ds+J_t-t,\qquad 0\le t\le T.
\]
The integral is continuous, whereas $J_t-t$ has jumps with
positive probability. Hence this equality cannot hold, and no solution exists for $u\equiv1$.
\end{example}

\section{Optimal control problem}\label{sec:pmp}

In this section, we study optimal control problems associated with \eqref{eq:main}.
For general coefficients, \eqref{eq:main} may have no solution or more than one solution for a given $(\xi,u)$. We therefore formulate the control problem over feasible triples.

For fixed $\xi\in\R^m$, define the set of feasible triples
\[
\begin{aligned}
\mathcal A_\xi:=\big\{(u,x,Y):{}&u\in\LP r,\ (x,Y)\in\LP n\times\Stwo m,\\
&(x,Y)\text{ solves \eqref{eq:main} for }(\xi,u)\big\}.
\end{aligned}
\]
Let $\mathcal C\subseteq\mathcal A_\xi$ be the set of admissible triples,
and let $J:\mathcal A_\xi\to(-\infty,+\infty]$ be a cost.

\subsection*{Problem $(\mathrm P_\xi)$} Find $(\bar u,\bar x,\bar Y)\in\mathcal C$ such that
\[
J(\bar u,\bar x,\bar Y)=\inf_{(u,x,Y)\in\mathcal C}J(u,x,Y).
\]

\begin{remark}
If $m=n$ and $E=I_n$, \eqref{eq:main} has a unique solution for every $u\in\LP r$. Thus Problem $(\mathrm P_\xi)$ is equivalent to the classical stochastic control problem for the corresponding SDE with jumps.
\end{remark}

\subsection{Feasible triples}\label{subsec:feasible-pairs}

To describe the feasible triples in $\mathcal A_\xi$, set $w=(x^\top,u^\top)^\top$ and introduce the matrices
\begin{equation}\label{eq:augmented-matrices}
\begin{alignedat}{2}
&\widehat E:=\begin{pmatrix}E&0\end{pmatrix}, &&\qquad
\widehat A:=\begin{pmatrix}A&B\end{pmatrix},\\
&\widehat C:=\begin{pmatrix}C&D\end{pmatrix}, &&\qquad
\widehat F(z):=\begin{pmatrix}F(z)&G(z)\end{pmatrix}.
\end{alignedat}
\end{equation}
Applying the recursion \eqref{eq:Vrec} to the augmented matrices, define $\mathcal W_0:=\R^{n+r}$ and, for $j\ge0$,
\begingroup
\begin{equation}\label{eq:augmented-consistency}
\mathcal W_{j+1}:=\bigl\{a\in\mathcal W_j:\ 
\widehat Aa,\widehat Ca\in\widehat E\mathcal W_j,\quad
\widehat F(z)a\in\widehat E\mathcal W_j\ (\nu\text{-a.e. }z)\bigr\}.
\end{equation}
\endgroup
The sequence stabilizes after at most $n+r$ strict inclusions. Set
\[
\begin{gathered}
\mathcal W_*:=\bigcap_{j\ge0}\mathcal W_j,\qquad
\mathcal H:=\widehat E\mathcal W_*,\qquad
\widehat{\mathcal N}:=\mathcal W_*\cap\ker\widehat E,\\
d:=\dim\mathcal H,\qquad k:=\dim\widehat{\mathcal N}.
\end{gathered}
\]
By the maximality argument of \cref{prop:max},
\begin{equation}\label{eq:augmented-inclusions}
\widehat A\mathcal W_*,\ \widehat C\mathcal W_*\subset\mathcal H,
\qquad \widehat F(z)\mathcal W_*\subset\mathcal H
\quad\text{for $\nu$-a.e. }z.
\end{equation}

To state the following theorem, we choose the matrices $\widehat U$, $\widehat V$, and $\widehat Z$ as follows.

When $d\ge1$, choose $\widehat U\in\R^{m\times d}$ whose columns form an orthonormal basis of $\mathcal H$. By \cref{lem:construction}(a), applied with $E=\widehat E$ and $\Vs=\mathcal W_*$, there is a unique $\widehat V\in\R^{(n+r)\times d}$ satisfying
\begin{equation}\label{eq:augmented-UV}
\widehat E\widehat V=\widehat U,\qquad
\Ran \widehat V=\mathcal W_*\cap\widehat{\mathcal N}^\perp.
\end{equation}
Write $\widehat V=(\widehat V_x^\top,\widehat V_u^\top)^\top$, where $\widehat V_x\in\R^{n\times d}$ and $\widehat V_u\in\R^{r\times d}$.

When $k\ge1$, choose $\widehat Z\in\R^{(n+r)\times k}$ whose columns form an orthonormal basis of $\widehat{\mathcal N}$.
Write $\widehat Z=(\widehat Z_x^\top,\widehat Z_u^\top)^\top$, where $\widehat Z_x\in\R^{n\times k}$ and $\widehat Z_u\in\R^{r\times k}$.
Since $\Ran\widehat V\subset\widehat{\mathcal N}^{\perp}$, we have $\widehat Z^\top\widehat V=0$ whenever $d,k\ge1$.

\Needspace{4\baselineskip}
We now give a representation of all feasible triples.

\begin{theorem}\label{thm:feasible-pairs}
\mbox{}\par\nobreak
\begin{enumerate}[label=\textup{(\alph*)}]
\item The set $\mathcal A_\xi$ is nonempty if and only if
\begin{equation}\label{eq:feasible-initial}
\xi\in\mathcal H.
\end{equation}
\item Suppose $\xi\in\mathcal H$. All feasible triples are given by the following four cases.
\begin{enumerate}[label=\textup{(\roman*)}]
\item $d,k\ge1$.
For each $v\in \LP k$, let $y^v\in\Stwo d$ be the unique solution~of
\begin{equation}\label{eq:augmented-SDE}
\begin{aligned}
y_t^v={}&\widehat U^\top\xi
+\int_0^t \widehat U^\top\widehat A(\widehat V y_{s-}^v+\widehat Z v_s)\,ds
+\int_0^t \widehat U^\top\widehat C(\widehat V y_{s-}^v+\widehat Z v_s)\,dW_s\\
&+\int_0^t\!\int_\Zz
\widehat U^\top\widehat F(z)(\widehat V y_{s-}^v+\widehat Z v_s)\,\tN(ds,dz).
\end{aligned}
\end{equation}
The correspondence
\begin{equation}\label{eq:feasible-bijection}
\LP k\longrightarrow\mathcal A_\xi,\quad
v\longmapsto (u^v,x^v,Y^v)
=\big(\widehat V_u y^v_-+\widehat Z_u v,
       \widehat V_x y^v_-+\widehat Z_x v,\widehat U y^v\big)
\end{equation}
is a bijection, with inverse $v=\widehat Z^\top(x^\top,u^\top)^\top$.

\item $d\ge1$ and $k=0$. Let $y\in\Stwo d$ be the unique solution of
\begin{equation}\label{eq:augmented-autonomous}
\begin{aligned}
y_t={}&\widehat U^\top\xi+\int_0^t\widehat U^\top\widehat A\widehat V y_{s-}\,ds
+\int_0^t\widehat U^\top\widehat C\widehat V y_{s-}\,dW_s\\
&+\int_0^t\!\int_\Zz \widehat U^\top\widehat F(z)\widehat V y_{s-}\,\tN(ds,dz).
\end{aligned}
\end{equation}
Then $\mathcal A_\xi$ consists of the single triple
\[
(u,x,Y)=(\widehat V_u y_-,\widehat V_x y_-,\widehat U y).
\]
\item $d=0$ and $k\ge1$. Then $\xi=0$, and all feasible triples are
\begin{equation}\label{eq:feasible-algebraic}
(u,x,Y)=(\widehat Z_u v,\widehat Z_x v,0),\qquad v\in \LP k.
\end{equation}
The map $v\mapsto(u,x,Y)$ in \eqref{eq:feasible-algebraic} is a bijection
from $\LP k$ onto $\mathcal A_\xi$, with inverse
$v=\widehat Z^\top(x^\top,u^\top)^\top$.
\item $d=k=0$. Then $\xi=0$ and the only feasible triple is
$(u,x,Y)=(0,0,0)$.
\end{enumerate}
\end{enumerate}
\end{theorem}

\begin{proof}
To prove necessity in (a), take $(u,x,Y)\in\mathcal A_\xi$ and set $w=(x^\top,u^\top)^\top$.
Equation \eqref{eq:main} becomes
\begin{equation}\label{eq:augmented-equation}
\begin{aligned}
Y_t={}&\xi+\int_0^t\widehat Aw_s\,ds
+\int_0^t\widehat Cw_s\,dW_s
+\int_0^t\!\int_{\Zz}\widehat F(z)w_s\,\tN(ds,dz),\\
Y={}&\widehat Ew\quad dt\otimes d\Pp\text{-a.e.}
\end{aligned}
\end{equation}
We use \cref{lem:projected,lem:construction} for \eqref{eq:augmented-equation} with
\[
(E,A,C,F,x)\mapsto(\widehat E,\widehat A,\widehat C,\widehat F,w),
\qquad (B,D,G,L,u)\mapsto(0,0,0,0,0).
\]
Since $w\in\mathcal W_0=\R^{n+r}$, \cref{lem:projected} with $\mathcal S=\mathcal W_j$ gives the implication
\[
\begin{aligned}
w\in\mathcal W_j\ \text{a.e.}
&\Longrightarrow
\begin{cases}
\widehat Aw,\widehat Cw\in\widehat E\mathcal W_j\quad\text{a.e.},\\
\widehat F(z)w\in\widehat E\mathcal W_j\quad\nu\text{-a.e. }z,
\ \text{for a.e. }(t,\omega),
\end{cases}\\
&\Longrightarrow w\in\mathcal W_{j+1}\quad\text{a.e.}
\end{aligned}
\]
By induction and \cref{lem:projected}, we obtain
\begin{equation}\label{eq:feasible-necessity}
w\in\mathcal W_*\quad\text{a.e.},\qquad
Y_t\in\mathcal H\quad\text{for all }t\in[0,T]\ \text{a.s.}
\end{equation}
In particular, $\xi=Y_0\in\mathcal H$.

Suppose that $\xi\in\mathcal H$. We prove (b), which also gives sufficiency in (a).

We first prove (i) and (ii). Suppose that $d\ge1$. For any $\kappa\in\LP{n+r}$ with $\kappa\in\widehat{\mathcal N}$ a.e., applying \cref{lem:construction}(b) to \eqref{eq:augmented-equation} with $L=0$, $g=d$, and $(U,V)=(\widehat U,\widehat V)$ gives a feasible triple satisfying
\[
w=\widehat Vy_-+\kappa,\qquad Y=\widehat Uy,
\]
where $y\in\Stwo d$ is the unique solution of
\begin{equation}\label{eq:augmented-kappa-SDE}
\left\{
\begin{aligned}
dy_t={}&\widehat U^\top\widehat A(\widehat Vy_{t-}+\kappa_t)\,dt
+\widehat U^\top\widehat C(\widehat Vy_{t-}+\kappa_t)\,dW_t\\
&+\int_\Zz\widehat U^\top\widehat F(z)(\widehat Vy_{t-}+\kappa_t)\,\tN(dt,dz),\\
y_0={}&\widehat U^\top\xi.
\end{aligned}
\right.
\end{equation}
Conversely, let $(u,x,Y)\in\mathcal A_\xi$ and set $w=(x^\top,u^\top)^\top$, $y=\widehat U^\top Y$. By \eqref{eq:feasible-necessity} and \cref{lem:orthogonal-projection},
\[
Y=\widehat Uy,\qquad \widehat E(w-\widehat Vy_-)=0\quad\text{a.e.}
\]
Since $w,\widehat Vy_-\in\mathcal W_*$ a.e., we have $w-\widehat Vy_-\in\widehat{\mathcal N}$ a.e.
Applying $\widehat U^\top$ to \eqref{eq:augmented-equation} shows that $y$ solves \eqref{eq:augmented-kappa-SDE} with $\kappa=w-\widehat Vy_-$.

If $k\ge1$, taking $\kappa=\widehat Zv$ for any $v\in \LP k$ reduces \eqref{eq:augmented-kappa-SDE} to \eqref{eq:augmented-SDE} and gives the feasible triple in \eqref{eq:feasible-bijection}. Thus the map in \eqref{eq:feasible-bijection} is well defined. For any feasible triple $(u,x,Y)$, since $w-\widehat Vy_-\in\widehat{\mathcal N}$ a.e. and $\widehat Z^\top\widehat V=0$, we have
\[
w-\widehat Vy_-=\widehat Zv,\qquad
v:=\widehat Z^\top w\in \LP k.
\]
Thus $y$ solves \eqref{eq:augmented-SDE}, and by uniqueness,
\[
y=y^v,\qquad (u,x,Y)=(u^v,x^v,Y^v),
\]
which proves surjectivity. Moreover, for every $v\in \LP k$,
\[
\widehat Z^\top\begin{pmatrix}x^v\\u^v\end{pmatrix}
=\widehat Z^\top(\widehat Vy_-^v+\widehat Zv)=v.
\]
This proves injectivity and gives the inverse map in (i).

If $k=0$, then $\widehat{\mathcal N}=\{0\}$, so every feasible triple satisfies $w=\widehat Vy_-$ a.e. Taking $\kappa=0$ in \eqref{eq:augmented-kappa-SDE} gives \eqref{eq:augmented-autonomous}, whose unique solution determines the single feasible triple in (ii).

To prove (iii) and (iv), suppose that $d=0$. Then $\xi=0$ and $\mathcal W_*=\widehat{\mathcal N}$. By \eqref{eq:augmented-inclusions},
\[
\widehat A\mathcal W_*=\widehat C\mathcal W_*=\{0\},\qquad
\widehat F(z)\mathcal W_*=\{0\}
\quad\text{for $\nu$-a.e. }z.
\]
It follows from \eqref{eq:augmented-equation} and \eqref{eq:feasible-necessity} that
\[
(u,x,Y)\in\mathcal A_\xi
\quad\Longleftrightarrow\quad
w\in\widehat{\mathcal N}\ \text{a.e.},\qquad Y\equiv0,
\]
where $w=(x^\top,u^\top)^\top$.

If $k\ge1$, since the columns of $\widehat Z$ form an orthonormal basis of $\widehat{\mathcal N}$, the map in \eqref{eq:feasible-algebraic} is well defined. For any feasible triple, we have
\[
v:=\widehat Z^\top w\in \LP k,\qquad
w=\widehat Z\widehat Z^\top w=\widehat Zv,
\]
which proves surjectivity. Since $\widehat Z^\top\widehat Zv=v$, the map is also injective, with inverse $v=\widehat Z^\top w$. This proves (iii).

If $k=0$, then $\widehat{\mathcal N}=\{0\}$, so that $\mathcal A_\xi=\{(0,0,0)\}$, proving (iv).
\end{proof}

\subsection{The equivalent reduced problem}\label{subsec:reduced-problem}

By \cref{thm:feasible-pairs}(a), $\mathcal A_\xi=\varnothing$ if $\xi\notin\mathcal H$. We therefore make the following assumption.
\begin{assumption}\label{ass:control-initial}
The fixed initial value satisfies $\xi\in\mathcal H$.
\end{assumption}
Throughout the rest of the paper, we work under Assumption~\ref{ass:control-initial}. In this section, let $\varnothing\ne\mathcal C\subseteq\mathcal A_\xi$.
For $k\ge1$, denote the bijection in \cref{thm:feasible-pairs} by
$\mathcal T_\xi(v)=(u^v,x^v,Y^v)$ and set
\[
\widetilde{\mathcal C}:=\{v\in \LP k:
\mathcal T_\xi(v)\in\mathcal C\},\qquad
\widetilde J(v):=J\big(\mathcal T_\xi(v)\big).
\]
We introduce the following control problem.

\subsection*{Problem $(\widetilde{\mathrm P}_\xi)$} Find $\bar v\in\widetilde{\mathcal C}$ such that
\[
\widetilde J(\bar v)=\inf_{v\in\widetilde{\mathcal C}}\widetilde J(v).
\]
For $d,k\ge1$, introduce the reduced coefficients
\begin{equation}\label{eq:general-redcoeff}
\begin{alignedat}{2}
A_0&=\widehat U^\top\widehat A\widehat V, &\qquad B_0&=\widehat U^\top\widehat A\widehat Z,\\
C_0&=\widehat U^\top\widehat C\widehat V, &D_0&=\widehat U^\top\widehat C\widehat Z,\\
F_0(z)&=\widehat U^\top\widehat F(z)\widehat V, &G_0(z)&=\widehat U^\top\widehat F(z)\widehat Z.
\end{alignedat}
\end{equation}
Thus \eqref{eq:augmented-SDE} reads
\begin{equation}\label{eq:general-redSDE}
\begin{aligned}
dy_t&=(A_0y_{t-}+B_0v_t)\,dt+(C_0y_{t-}+D_0v_t)\,dW_t\\
&\quad+\int_\Zz[F_0(z)y_{t-}+G_0(z)v_t] \,\widetilde N(dt,dz),\\
y_0&=\widehat U^\top\xi.
\end{aligned}
\end{equation}

The bijection $\mathcal T_\xi$ gives the following equivalence of the two control problems.

\begin{proposition}\label{prop:feasible-control-equivalence}
If $k\ge1$, Problems $(\mathrm P_\xi)$ and $(\widetilde{\mathrm P}_\xi)$ have the same optimal value:
\begin{equation}\label{eq:feasible-cost-equivalence}
\inf_{(u,x,Y)\in\mathcal C}J(u,x,Y)
=\inf_{v\in\widetilde{\mathcal C}}\widetilde J(v).
\end{equation}
Their minimizers correspond bijectively under $\mathcal T_\xi$.
If $k=0$, $\mathcal C$ consists of the unique feasible triple,
whose cost is the optimal value.
\end{proposition}

\begin{proof}
For $k\ge1$, the restriction of $\mathcal T_\xi$ is a bijection from $\widetilde{\mathcal C}$ onto $\mathcal C$, with $\widetilde J(v)=J(\mathcal T_\xi(v))$. Hence
\[
\{\widetilde J(v):v\in\widetilde{\mathcal C}\}
=\{J(u,x,Y):(u,x,Y)\in\mathcal C\}.
\]
Taking infima gives \eqref{eq:feasible-cost-equivalence}, and the bijection preserves minimizers.
The assertion for $k=0$ follows from \cref{thm:feasible-pairs}.
\end{proof}

The following example shows that $\mathcal A_\xi\ne\varnothing$ does not imply that every $u\in\LP r$ admits a solution of \eqref{eq:main}.

\begin{example}\label{ex:feasible-control}
Take $E=\diag(1,0)$, $A=\begin{psmallmatrix}0&1\\1&0\end{psmallmatrix}$,
$B=(0,1)^\top$, $C=D=F=G=0$ and $\xi=(\eta,0)^\top$.
Writing $x=(x_1,x_2)^\top$ and $y=Y_1$, the state equation gives
\[
y_t=\eta+\int_0^t x_{2,s}\,ds,\qquad
x_1=y,\quad u=-y\quad\text{a.e.},\qquad Y=(y,0)^\top.
\]
In particular, $u=\mathbf1_{(\tau,T]}$, $0<\tau<T$, is not feasible: $u=-y$ a.e. would require a continuous function to agree a.e. with this step function, which is impossible.
For $w=(x_1,x_2,u)^\top$, \eqref{eq:augmented-consistency} gives
$\mathcal W_1=\{(a,b,-a)^\top:a,b\in\R\}$ and
$\widehat E\mathcal W_1=\Span\{(1,0)^\top\}$.
Applying \eqref{eq:augmented-consistency} again gives
$\mathcal W_2=\mathcal W_1=\mathcal W_*$.  Thus
\[
\mathcal W_*=\{(a,b,-a)^\top:a,b\in\R\},\qquad
\widehat U=\binom10,\quad \widehat V=\begin{pmatrix}1\\0\\-1\end{pmatrix},\quad
\widehat Z=\begin{pmatrix}0\\1\\0\end{pmatrix}.
\]
\Needspace{4\baselineskip}
For $v\in L^2_{\cP}(\R)$, let
\[
y_t=\eta+\int_0^t v_s\,ds,\qquad 0\le t\le T.
\]
Then all feasible triples $(u,x,Y)$ are given by
\[
\begin{alignedat}{2}
&u_t=-y_t,\quad x_t=\binom{y_t}{v_t}
&&\qquad dt\otimes d\Pp\text{-a.e.},\\[2pt]
&Y_t=\binom{y_t}{0}
&&\qquad\text{for all }t\in[0,T]\ \text{a.s.}
\end{alignedat}
\]
\end{example}

\subsection{Pontryagin maximum principle}

We now consider Problem $(\mathrm P_\xi)$ with the cost $J:\mathcal A_\xi\to\R$ defined by
\[
J(u,x,Y)=\E\left[\int_0^T\ell(t,x_t,u_t)\,dt+\Phi(Y_T)\right].
\]
The following regularity and growth conditions on $\ell$ and $\Phi$ will be used to establish a Pontryagin maximum principle.

\begin{assumption}\label{ass:HMP}
The function $\ell:[0,T]\times\R^n\times\R^r\to\R$ is Borel measurable and $C^1$ in $(x,u)$. There are $K>0$ and $\rho\in L^1(0,T)$ such that
\begin{equation*}
\begin{aligned}
&|\ell(t,x,u)|\le\rho(t)+K(|x|^2+|u|^2),\\
&|\nabla_x\ell(t,x,u)|+|\nabla_u\ell(t,x,u)|\le K(1+|x|+|u|).
\end{aligned}
\end{equation*}
The terminal cost $\Phi\in C^1(\R^m)$ satisfies
\[
|\Phi(y)|\le K(1+|y|^2),\qquad |\nabla_y\Phi(y)|\le K(1+|y|).
\]
\end{assumption}

We use the notation of Sections~\ref{subsec:feasible-pairs} and~\ref{subsec:reduced-problem}. Assume $k\ge1$ and that $\widetilde{\mathcal C}$ is convex. First consider $d=0$. By \cref{thm:feasible-pairs}(b)(iii), the feasible triples are given by \eqref{eq:feasible-algebraic}. Put $\psi(t,a):=\ell(t,\widehat Z_xa,\widehat Z_ua)$.
Then
\[
\begin{aligned}
&\widetilde J(v)=\E\int_0^T\psi(t,v_t)\,dt+\Phi(0),\\
&\nabla_a\psi(t,a)=\widehat Z_x^\top\nabla_x\ell(t,\widehat Z_xa,\widehat Z_ua)+\widehat Z_u^\top\nabla_u\ell(t,\widehat Z_xa,\widehat Z_ua).
\end{aligned}
\]
Every minimizer $\bar v\in\widetilde{\mathcal C}$ satisfies the following necessary condition in integral form:
\[
\E\int_0^T\langle\nabla_a\psi(t,\bar v_t),v_t-\bar v_t\rangle\,dt\ge0
\qquad (v\in\widetilde{\mathcal C}).
\]
If $\psi(t,\cdot)$ is convex for a.e. $t$, this condition is also sufficient.

Now assume $d\ge1$. Define
\[
\widetilde\ell(t,y,v)=\ell(t,\widehat V_xy+\widehat Z_xv,
                                  \widehat V_uy+\widehat Z_uv),\qquad
\widetilde\Phi(y)=\Phi(\widehat U y).
\]
By \eqref{eq:feasible-bijection},
\begin{equation}\label{eq:feasible-running-cost}
\widetilde J(v)=\E\left[\int_0^T
\widetilde\ell(t,y^v_{t-},v_t)\,dt+\widetilde\Phi(y^v_T)\right].
\end{equation}
Thus Problem $(\mathrm P_\xi)$ is equivalent to the control problem for the reduced SDE \eqref{eq:general-redSDE} with cost \eqref{eq:feasible-running-cost}.

For existence and uniqueness of the adjoint BSDE driven by the Brownian motion $W$ and the Poisson random measure $N$, we impose the following assumption.
\begin{assumption}\label{ass:BPfiltration}
The filtration $\Ff$ is the usual augmentation of the natural filtration generated by $(W,N)$.
\end{assumption}

For maximum principles for stochastic control problems with jumps, see \cite{OksendalSulem2019,SongTangWu2020}. We first give a duality identity.

\begin{lemma}\label{lem:FBduality}
Let $\delta v\in \LP k$ and let $\zeta\in\Stwo d$ solve
\[
\begin{aligned}
d\zeta_t={}&(A_0\zeta_{t-}+B_0\delta v_t)\,dt
 +(C_0\zeta_{t-}+D_0\delta v_t)\,dW_t\\
 &+\int_{\Zz}[F_0(z)\zeta_{t-}+G_0(z)\delta v_t]\,\widetilde N(dt,dz),
\qquad \zeta_0=0.
\end{aligned}
\]
\Needspace{6\baselineskip}
Let $f\in \LP d$, $\chi\in L^2(\Omega,\mathcal F_T;\R^d)$, and suppose
\[
(p,q,r)\in\Stwo d\times \LP d\times \LPnu d
\]
satisfies
\[
\begin{aligned}
dp_t={}&-\left[A_0^\top p_{t-}+C_0^\top q_t
+\int_{\Zz}F_0(z)^\top r_t(z)\,\nu(dz)+f_t\right]\,dt\\
&+q_t\,dW_t+\int_{\Zz}r_t(z)\,\widetilde N(dt,dz),
\qquad p_T=\chi.
\end{aligned}
\]
Then
\begin{equation}\label{eq:FBduality}
\begin{aligned}
&\E[\chi^\top\zeta_T]+\E\int_0^Tf_t^\top\zeta_{t-}\,dt\\
&\quad=\E\int_0^T\Big[
B_0^\top p_{t-}+D_0^\top q_t
+\int_{\Zz}G_0(z)^\top r_t(z)\,\nu(dz)
\Big]^\top\delta v_t\,dt.
\end{aligned}
\end{equation}
\end{lemma}
\begin{proof}
Apply It\^o's formula with jumps to $p_t^\top\zeta_t$. Substituting the forward and backward equations and taking expectations gives \eqref{eq:FBduality}.
\end{proof}

For a nonempty closed convex set $\mathbb V\subset\R^k$, define
\[
\mathcal V_{ad}:=\{v\in \LP k:v_t\in\mathbb V\text{ a.e.}\}.
\]

The following theorem gives a Pontryagin maximum principle for the reduced control problem.

\begin{theorem}\label{thm:PMP}
Suppose $d,k\ge1$, Assumptions~\ref{ass:HMP} and~\ref{ass:BPfiltration} hold, and $\widetilde{\mathcal C}$ is convex.
Let $\bar v\in\widetilde{\mathcal C}$ minimize $\widetilde J$, and let $\bar y=y^{\bar v}$ be the unique solution of \eqref{eq:general-redSDE}.
Then the BSDE
\begin{equation}\label{eq:adjoint}
\left\{\begin{aligned}
dp_t={}&-\Big[A_0^\top p_{t-}+C_0^\top q_t
 +\int_\Zz F_0(z)^\top r_t(z)\,\nu(dz)
 +\nabla_y\widetilde\ell(t,\bar y_{t-},\bar v_t)\Big]\,dt\\
&+q_t\,dW_t+\int_\Zz r_t(z)\,\widetilde N(dt,dz),\\
p_T={}&\nabla_y\widetilde\Phi(\bar y_T)
\end{aligned}\right.
\end{equation}
has a unique solution $(p,q,r)$ in
$\mathcal S^2(\R^d)\times L^2_{\cP}(\R^d)\times L^2_{\cP,\nu}(\R^d)$.
Writing
\begin{equation}\label{eq:reduced-gradient}
g_t=B_0^\top p_{t-}+D_0^\top q_t+
\int_\Zz G_0(z)^\top r_t(z)\,\nu(dz)
+\nabla_v\widetilde\ell(t,\bar y_{t-},\bar v_t),
\end{equation}
the following conditions hold.
\begin{enumerate}[label=\textup{(\alph*)}]
\item For every $v\in\widetilde{\mathcal C}$,
\begin{equation}\label{eq:VI}
\E\int_0^T\langle g_t,v_t-\bar v_t\rangle dt\ge0.
\end{equation}
\item If $\widetilde{\mathcal C}=\mathcal V_{ad}$, then
\[
\langle g_t,a-\bar v_t\rangle\ge0\quad\text{for all }a\in\mathbb V,
\quad dt\otimes d\Pp\text{-a.e.}
\]
In particular, $g=0$ a.e. when $\mathbb V=\R^k$.
\end{enumerate}
\end{theorem}

\begin{proof}
We first prove (a). Fix $v\in\widetilde{\mathcal C}$, set $\delta v=v-\bar v$, and define
$v^\varepsilon=\bar v+\varepsilon\delta v$, $0\le\varepsilon\le1$.
By convexity, $v^\varepsilon\in\widetilde{\mathcal C}$.
Linearity of \eqref{eq:general-redSDE} gives the exact identity
$y^\varepsilon-\bar y=\varepsilon\zeta$, where
\begin{equation}\label{eq:firstvar}
\begin{aligned}
d\zeta_t={}&(A_0\zeta_{t-}+B_0\delta v_t)\,dt
 +(C_0\zeta_{t-}+D_0\delta v_t)\,dW_t\\
&+\int_\Zz[F_0(z)\zeta_{t-}+G_0(z)\delta v_t]\,\widetilde N(dt,dz),
\qquad \zeta_0=0.
\end{aligned}
\end{equation}
By Assumption~\ref{ass:HMP} and the standard $L^2$ estimate for \eqref{eq:firstvar}, differentiation of \eqref{eq:feasible-running-cost} gives
\begingroup
\begin{equation}\label{eq:cost-derivative}
\begin{aligned}
&\left.\frac d{d\varepsilon}\widetilde J(v^\varepsilon)\right|_{0+}\\
&\quad=\E\int_0^T\big[\nabla_y\widetilde\ell(t,\bar y_{t-},\bar v_t)^\top\zeta_{t-}
 +\nabla_v\widetilde\ell(t,\bar y_{t-},\bar v_t)^\top\delta v_t\big]\,dt\\
&\hphantom{\quad=}{}+\E[\nabla_y\widetilde\Phi(\bar y_T)^\top\zeta_T].
\end{aligned}
\end{equation}
\endgroup
By Assumptions~\ref{ass:HMP} and~\ref{ass:BPfiltration} and \cite[Theorem~1]{KrusePopier2016}, the BSDE \eqref{eq:adjoint} has a unique solution.
Apply \cref{lem:FBduality} with the variation $\delta v$,
$f_t=\nabla_y\widetilde\ell(t,\bar y_{t-},\bar v_t)$ and
$\chi=\nabla_y\widetilde\Phi(\bar y_T)$.  It gives
\begingroup
\interdisplaylinepenalty=10000
\begin{equation}\label{eq:duality-PMP}
\begin{aligned}
&\E[\nabla_y\widetilde\Phi(\bar y_T)^\top\zeta_T]\\
&\quad=\E\int_0^T\Big[B_0^\top p_{t-}+D_0^\top q_t
 +\int_\Zz G_0(z)^\top r_t(z)\,\nu(dz)\Big]^\top\delta v_t\,dt\\
&\hphantom{\quad=}{}-\E\int_0^T\nabla_y\widetilde\ell(t,\bar y_{t-},\bar v_t)^\top\zeta_{t-}\,dt.
\end{aligned}
\end{equation}
\endgroup
Substitution into \eqref{eq:cost-derivative} yields
\begin{equation}\label{eq:global-VI}
\left.\frac d{d\varepsilon}\widetilde J(v^\varepsilon)\right|_{0+}
=\E\int_0^T\langle g_t,\delta v_t\rangle dt.
\end{equation}
Optimality makes this derivative nonnegative for every
$v\in\widetilde{\mathcal C}$, proving \eqref{eq:VI}.

To prove (b), assume $\widetilde{\mathcal C}=\mathcal V_{ad}$ and choose a countable dense set $\{a_j\}_{j\ge1}\subset\mathbb V$. For $j,m\ge1$, put
\[
A_{j,m}:=\{(t,\omega):\langle g_t,a_j-\bar v_t\rangle<-1/m\},\qquad
v^{j,m}:=\bar v+(a_j-\bar v)\mathbf1_{A_{j,m}}.
\]
Since $v^{j,m}\in\mathcal V_{ad}$, part (a) gives
\[
0\le \E\int_0^T\langle g_t,v_t^{j,m}-\bar v_t\rangle\,dt
\le-\frac1m(dt\otimes d\Pp)(A_{j,m}).
\]
Thus each $A_{j,m}$ is null. By countability and continuity in $a$, the pointwise inequality holds for all $a\in\mathbb V$ outside one null set. If $\mathbb V=\R^k$, take $v=\bar v-g$ in \eqref{eq:VI}. Then $0\le-\E\int_0^T|g_t|^2\,dt$, so $g=0$ a.e.
\end{proof}

\begin{remark}
Let $\mathbb U\subset\R^r$ be nonempty and convex, and consider
\[
\mathcal C=\{(u,x,Y)\in\mathcal A_\xi:
 u_t\in\mathbb U\text{ a.e.}\}.
\]
For $d,k\ge1$, the corresponding set of controls for \eqref{eq:general-redSDE} is
\[
\widetilde{\mathcal C}=\{v\in \LP k:
 \widehat V_u y^v_-+\widehat Z_uv\in\mathbb U\text{ a.e.}\}.
\]
The map $v\mapsto y^v$ is affine, so $\widetilde{\mathcal C}$ is convex. However, $\widetilde{\mathcal C}$ need not equal $\mathcal V_{ad}$ for any fixed convex set $\mathbb V$, and \cref{thm:PMP}(b) need not apply.
One way to avoid this difficulty is to assume universal well-posedness at $\xi$. By \cref{thm:main}(d), the control problem is then equivalent to one with control $u$ and admissible set
\[
\mathcal U_{ad}:=\{u\in \LP r:
 u_t\in\mathbb U\text{ a.e.}\}.
\]
For $h\ge1$, the cost is $J(u,Vy^u_-+Lu,Uy^u)$, with the notation of \cref{thm:main}(d).
\end{remark}

We also have the following sufficient condition for optimality.

\begin{corollary}\label{cor:sufficientPMP}
Suppose $d,k\ge1$ and Assumption~\ref{ass:HMP} holds.
Let $\bar v\in\widetilde{\mathcal C}$, and let $\bar y$ be the corresponding solution of \eqref{eq:general-redSDE}. Suppose $(p,q,r)$ solves \eqref{eq:adjoint} along this pair.
If $\widetilde\ell(t,\cdot,\cdot)$ is jointly convex on $\R^d\times\R^k$ for a.e. $t$, $\widetilde\Phi$ is convex, and \eqref{eq:VI} holds, then $\bar v$ is globally optimal.
\end{corollary}
\begin{proof}
Fix $v\in\widetilde{\mathcal C}$, and let $y$ solve \eqref{eq:general-redSDE} with control $v$. Put $\delta y=y-\bar y$ and $\delta v=v-\bar v$.
Convexity and the adjoint terminal condition give
\begin{equation}\label{eq:terminal-convex}
\widetilde\Phi(y_T)-\widetilde\Phi(\bar y_T)
\ge\nabla_y\widetilde\Phi(\bar y_T)^\top\delta y_T=p_T^\top\delta y_T.
\end{equation}
Joint convexity of the running cost gives
\[
\widetilde\ell(t,y_{t-},v_t)-\widetilde\ell(t,\bar y_{t-},\bar v_t)
\ge\nabla_y\widetilde\ell(t,\bar y_{t-},\bar v_t)^\top\delta y_{t-}
 +\nabla_v\widetilde\ell(t,\bar y_{t-},\bar v_t)^\top\delta v_t.
\]
By \cref{lem:FBduality} with $f_t=\nabla_y\widetilde\ell(t,\bar y_{t-},\bar v_t)$ and $\chi=\nabla_y\widetilde\Phi(\bar y_T)$, these inequalities yield
\[
\widetilde J(v)-\widetilde J(\bar v)
\ge\E\int_0^T\langle g_t,v_t-\bar v_t\rangle dt\ge0
\]
by \eqref{eq:VI}. This proves optimality.
\end{proof}

\section{Finite-horizon LQ control problem}\label{sec:LQ}

We consider the finite-horizon LQ control problem with state equation \eqref{eq:main}. For LQ control of ordinary stochastic systems with jumps, see \cite{LiWuYu2018,LiShi2022,Meng2014,WuTangMeng2023}.

Take $\mathcal C=\mathcal A_\xi$. For $(u,x,Y)\in\mathcal A_\xi$, define
\begin{equation}\label{eq:LQcost}
\mathcal J_T(u,x,Y)=\frac12\E\int_0^T(x_t^\top Qx_t+u_t^\top Ru_t)\,dt
+\frac12\E[Y_T^\top HY_T],
\end{equation}
where $Q\in\Ssym^n$, $R\in\Ssym^r$, and $H\in\Ssym^m$ are deterministic. We use the notation of Sections~\ref{subsec:feasible-pairs} and~\ref{subsec:reduced-problem} and assume $k=\dim\widehat{\mathcal N}\ge1$. Set $\mathsf W:=\diag(Q,R)$ and define
\begingroup
\begin{equation*}
J_T(v):=\mathcal J_T(\mathcal T_\xi(v)),\qquad v\in \LP k.
\end{equation*}
\endgroup

If $d=0$, then $\xi=0$ and \eqref{eq:feasible-algebraic} gives
\begingroup
\begin{equation*}
J_T(v)=\frac12\E\int_0^T v_t^\top R_0v_t\,dt,\qquad
R_0=\widehat Z^\top\mathsf W\widehat Z.
\end{equation*}
\endgroup
If $R_0\ge0$, then $v=0$ is optimal, uniquely so when $R_0>0$, with optimal triple $(0,0,0)$ and value zero. If $a^\top R_0a<0$ for some $a\in\R^k$, then $\inf_v J_T(v)=-\infty$.

We further assume $d\ge1$ throughout the remainder of this section. The matrices $\widehat U,\widehat V$ are defined in \cref{subsec:feasible-pairs}, and the coefficients $A_0,B_0,C_0,D_0,F_0,G_0$ in \eqref{eq:general-redcoeff}. For $0\le s<T$, $\eta\in\R^d$, and $v\in L^2_{\cP}(s,T;\R^k)$, let $y=y^{s,\eta,v}$ be the unique solution of
\begin{equation}\label{eq:interval-redSDE}
\left\{\begin{aligned}
dy_t={}&(A_0y_{t-}+B_0v_t)\,dt+(C_0y_{t-}+D_0v_t)\,dW_t\\
&+\int_{\Zz}[F_0(z)y_{t-}+G_0(z)v_t] \,\widetilde N(dt,dz),\quad s<t\le T,\\
y_s={}&\eta.
\end{aligned}\right.
\end{equation}
For $s=0$ and $\eta=\widehat U^\top\xi$, this equation is \eqref{eq:general-redSDE}.


Define
\begingroup
\begin{equation}\label{eq:redweights}
\begin{pmatrix}Q_0&S_0\\S_0^\top&R_0\end{pmatrix}
=\begin{pmatrix}\widehat V&\widehat Z\end{pmatrix}^{\!T}
\mathsf W\begin{pmatrix}\widehat V&\widehat Z\end{pmatrix},\qquad
H_0=\widehat U^\top H\widehat U.
\end{equation}
\endgroup
For the solution $y=y^{s,\eta,v}$ of \eqref{eq:interval-redSDE}, define
\begin{equation}\label{eq:intervalLQcost}
J_{s,T}(\eta;v):=\frac12\E\int_s^T
[y_{t-}^\top Q_0y_{t-}+2y_{t-}^\top S_0v_t+v_t^\top R_0v_t]\,dt
+\frac12\E[y_T^\top H_0y_T].
\end{equation}
In particular, $J_T(v)=J_{0,T}(\widehat U^\top\xi;v)$.
For $K\in\Ssym^d$, define
\begin{align}
Q_K&:=Q_0+KA_0+A_0^\top K+C_0^\top KC_0
+\int_{\Zz}F_0(z)^\top KF_0(z)\,\nu(dz),\label{eq:QK}\\
S_K&:=S_0+KB_0+C_0^\top KD_0
+\int_{\Zz}F_0(z)^\top KG_0(z)\,\nu(dz),\label{eq:SK}\\
R_K&:=R_0+D_0^\top KD_0
+\int_{\Zz}G_0(z)^\top KG_0(z)\,\nu(dz),\label{eq:RK}\\
H_K&:=H_0-K,\qquad
W_K:=\begin{pmatrix}Q_K&S_K\\S_K^\top&R_K\end{pmatrix}.\label{eq:HKWK}
\end{align}

Motivated by the subsolution conditions in \cite{Du2015} and the equivalent cost functional method in \cite{WangWang2024}, we introduce the following assumption.

\begin{assumption}\label{ass:LQ-shift}
There exist $K\in\Ssym^d$ and $\delta>0$ such that
\[
H_K\ge0,\qquad R_K\ge\delta I_k,\qquad W_K\ge0.
\]
\end{assumption}
Since $R_K>0$, the conditions in Assumption~\ref{ass:LQ-shift} are equivalent to
\begin{equation}\label{eq:Schur-effective}
\widehat Q_K:=Q_K-S_KR_K^{-1}S_K^\top\ge0,
\qquad R_K\ge\delta I_k,
\qquad H_K\ge0.
\end{equation}

It\^o's formula applied to $y^\top Ky$ gives the following identity for $J_{s,T}$.

\begin{lemma}\label{lem:weight-shift}
For $K\in\Ssym^d$, $0\le s<T$, $\eta\in\R^d$ and
$v\in L^2_{\cP}(s,T;\R^k)$, let $y=y^{s,\eta,v}$ solve
\eqref{eq:interval-redSDE}. Then
\begin{equation}\label{eq:weight-shift}
\begin{aligned}
J_{s,T}(\eta;v)-\frac12\eta^\top K\eta
={}&\frac12\E\int_s^T
\big[y_{t-}^\top Q_Ky_{t-}+2y_{t-}^\top S_Kv_t+v_t^\top R_Kv_t\big]\,dt\\
&+\frac12\E[y_T^\top H_Ky_T].
\end{aligned}
\end{equation}
\end{lemma}
\begin{proof}
It\^o's formula with jumps gives
\begin{equation*}
\begin{aligned}
&\E[y_T^\top Ky_T]-\eta^\top K\eta\\
&\quad=\E\int_s^T\big[y_{t-}^\top(Q_K-Q_0)y_{t-}\\
&\hphantom{\quad=\E\int_s^T\big[}{}+2y_{t-}^\top(S_K-S_0)v_t
+v_t^\top(R_K-R_0)v_t\big]\,dt.
\end{aligned}
\end{equation*}
Substituting into \eqref{eq:intervalLQcost} proves \eqref{eq:weight-shift}.
\end{proof}

For $P\in\Ssym^d$ set
\begin{align}
\mathcal R(P)&:=R_0+D_0^\top PD_0
+\int_{\Zz}G_0(z)^\top PG_0(z)\,\nu(dz),\label{eq:Rcal}\\
\mathcal M(P)&:=PB_0+C_0^\top PD_0
+\int_{\Zz}F_0(z)^\top PG_0(z)\,\nu(dz)+S_0.\label{eq:Mcal}
\end{align}
For $0\le s<T$, a solution on $[s,T]$ is a function $P\in C^1([s,T];\Ssym^d)$ with $\mathcal R(P(t))>0$ for all $t\in[s,T]$ that satisfies
\begingroup
\begin{equation}\label{eq:DRE}
\left\{
\begin{aligned}
\dot P&=-PA_0-A_0^\top P-C_0^\top PC_0-Q_0\\
&\quad-\int_\Zz F_0(z)^\top PF_0(z)\,\nu(dz)
+\mathcal M(P)\mathcal R(P)^{-1}\mathcal M(P)^\top,\\
P(T)&=H_0.
\end{aligned}
\right.
\end{equation}
\endgroup

The Riccati equation leads to the following completion-of-squares identity.

\begin{lemma}\label{lem:completion-squares}
Let $0\le s<T$ and let $P\in C^1([s,T];\Ssym^d)$ solve \eqref{eq:DRE} with $\mathcal R(P(t))>0$ for all $t\in[s,T]$. Set $\Theta_P(t):=\mathcal R(P(t))^{-1}\mathcal M(P(t))^\top$.
Then, for every $\eta\in\R^d$ and $v\in L^2_{\cP}(s,T;\R^k)$, with $y=y^{s,\eta,v}$,
\begin{equation}\label{eq:squares}
J_{s,T}(\eta;v)-\frac12\eta^\top P(s)\eta
=\frac12\E\int_s^T
[v_t+\Theta_P(t)y_{t-}]^\top\mathcal R(P(t))
[v_t+\Theta_P(t)y_{t-}]\,dt.
\end{equation}
\end{lemma}
\begin{proof}
Writing $P=P(t)$, It\^o's formula with jumps and taking expectations give
\begingroup
\begin{equation*}
\begin{aligned}
&\E[y_T^\top P(T)y_T]-\eta^\top P(s)\eta\\
&\quad=\E\int_s^T\Bigg\{y_{t-}^\top\Big[\dot P+PA_0+A_0^\top P+C_0^\top PC_0
+\int_{\Zz}F_0(z)^\top PF_0(z)\,\nu(dz)\Big]y_{t-}\\
&\hphantom{\quad=\E\int_s^T\Bigg\{}{}+2y_{t-}^\top[\mathcal M(P)-S_0]v_t
 +v_t^\top[\mathcal R(P)-R_0]v_t\Bigg\}\,dt.
\end{aligned}
\end{equation*}
\endgroup
Combining this identity with \eqref{eq:intervalLQcost} and \eqref{eq:DRE} gives \eqref{eq:squares}.
\end{proof}

For global existence of $P$, we use the following standard ODE continuation theorem \cite[Theorems~2.2, 2.13 and Corollary~2.15]{Teschl2012}.
\begin{theorem}\label{thm:ODE-continuation}
Let $M\ge1$, $D\subset\R^M$ be open and $f:D\to\R^M$ be locally Lipschitz.
For every $t_0\in\R$ and $x_0\in D$, the initial-value problem
\[
\dot x(t)=f(x(t)),\qquad x(t_0)=x_0,
\]
has a unique local $C^1$ solution and a unique maximal extension
$x:(a,b)\to D$, where $-\infty\le a<t_0<b\le\infty$.
If $a> -\infty$, then $x(t)$ eventually leaves every compact subset
of $D$ as $t\downarrow a$; the analogous conclusion holds as
$t\uparrow b$ when $b<\infty$.
\end{theorem}

Under Assumption~\ref{ass:LQ-shift}, we obtain a solution of \eqref{eq:DRE} on $[0,T]$, together with the optimal feedback and value.

\begin{theorem}\label{thm:Riccati}
Suppose $d,k\ge1$, and let $K\in\Ssym^d$ and $\delta>0$ satisfy the inequalities in Assumption~\ref{ass:LQ-shift}. Then \eqref{eq:DRE} has a unique solution $P\in C^1([0,T];\Ssym^d)$ satisfying $\mathcal R(P(t))>0$ for all $t\in[0,T]$. Moreover,
\[
P(t)\ge K,\qquad \mathcal R(P(t))\ge R_K\ge\delta I_k,
\qquad 0\le t\le T.
\]
Define
\begin{equation}\label{eq:Theta}
\Theta(t):=\mathcal R(P(t))^{-1}\mathcal M(P(t))^\top.
\end{equation}
Then the unique minimizer is given by the predictable feedback
\begin{equation}\label{eq:feedback}
\bar v_t=-\Theta(t)\bar y_{t-}.
\end{equation}
Here $\bar y\in\Stwo d$ is the unique solution of \eqref{eq:general-redSDE} with the feedback \eqref{eq:feedback}.
The corresponding optimal feasible triple is
\begin{equation}\label{eq:optstate}
\begin{aligned}
\bar u_t&=(\widehat V_u-\widehat Z_u\Theta(t))\bar y_{t-},\\
\bar x_t&=(\widehat V_x-\widehat Z_x\Theta(t))\bar y_{t-},\\
\bar Y_t&=\widehat U\bar y_t.
\end{aligned}
\end{equation}
The optimal value is
\begin{equation}\label{eq:value}
\inf_vJ_T(v)=\frac12y_0^\top P(0)y_0,
\qquad y_0=\widehat U^\top\xi.
\end{equation}
\end{theorem}

\begin{proof}
We first prove existence.
By \eqref{eq:general-redcoeff}, the maps
$P\mapsto\mathcal R(P)$ and $P\mapsto\mathcal M(P)$ are affine
and continuous on $\Ssym^d$.  Consequently, $\mathcal O:=\{P\in\Ssym^d:\mathcal R(P)>0\}$ is open, and the right-hand side of \eqref{eq:DRE} is continuously
differentiable, hence locally Lipschitz, on $\mathcal O$.
Since $H_0-K=H_K\ge0$,
\[
\mathcal R(H_0)=R_K+D_0^\top H_KD_0
+\int_{\Zz}G_0(z)^\top H_KG_0(z)\,\nu(dz)\ge R_K\ge\delta I_k.
\]
Thus \Cref{thm:ODE-continuation} gives a unique maximal solution with $P(T)=H_0$ on $(a,b)$, where $a<T<b$.

Fix $s\in(a,T)\cap[0,T)$. Both $P$ and
$\Theta_P=\mathcal R(P)^{-1}\mathcal M(P)^\top$ are bounded on
$[s,T]$.  The linear closed-loop equation with
$v^*_t=-\Theta_P(t)y^*_{t-}$ therefore has a unique solution in
$\mathcal S^2(s,T;\R^d)$ and $v^*\in L^2_{\cP}(s,T;\R^k)$.
Applying \eqref{eq:squares} to $v^*$ and $v=0$, and using \eqref{eq:weight-shift} and Assumption~\ref{ass:LQ-shift}, we obtain
\begin{equation}\label{eq:Riccati-prior-bound}
\frac12\eta^\top K\eta\le \frac12\eta^\top P(s)\eta
=J_{s,T}(\eta;v^*)\le J_{s,T}(\eta;0),
\qquad \eta\in\R^d.
\end{equation}
For the zero-control solution of \eqref{eq:interval-redSDE}, the standard second-moment estimate gives
\[
\E|y_t^{s,\eta,0}|^2\le e^{\kappa(t-s)}|\eta|^2,\qquad
\kappa:=2\|A_0\|+\|C_0\|^2+\int_{\Zz}\|F_0(z)\|^2\,\nu(dz).
\]
Consequently, uniformly in $0\le s\le T$,
\[
J_{s,T}(\eta;0)
\le\frac{C_T}{2}|\eta|^2,\qquad
C_T:=e^{\kappa T}\big(T\|Q_0\|+\|H_0\|\big).
\]
We obtain the following estimates, uniform in $s$:
\begin{equation}\label{eq:Riccati-uniform-bound}
K\le P(s)\le C_TI_d,
\qquad \mathcal R(P(s))\ge R_K\ge\delta I_k,
\qquad s\in(a,T]\cap[0,T].
\end{equation}
The second inequality in \eqref{eq:Riccati-uniform-bound} follows from
\[
\mathcal R(P(s))=R_K+D_0^\top(P(s)-K)D_0
+\int_{\Zz}G_0(z)^\top(P(s)-K)G_0(z)\,\nu(dz)\ge R_K.
\]
If $a\ge0$, the bounds keep $P(s)$ in the compact set $\{P\in\Ssym^d:K\le P\le C_TI_d\}\subset\mathcal O$ as $s\downarrow a$, contrary to \cref{thm:ODE-continuation}.  Thus $a<0$, and
\eqref{eq:Riccati-uniform-bound} holds for every $s\in[0,T]$.
Uniqueness among solutions with $\mathcal R(P)>0$ follows from
local ODE uniqueness on $\mathcal O$.

\Needspace{4\baselineskip}
\emph{Optimal feedback and value.}
With $P$ defined on $[0,T]$, the closed-loop SDE with
$\bar v_t=-\Theta(t)\bar y_{t-}$ has a unique solution in
$\Stwo d$.  By \eqref{eq:squares} with $s=0$ and $\eta=y_0$, the control $\bar v$ satisfies
$J_T(\bar v)=\frac12y_0^\top P(0)y_0$; any other optimal control must
satisfy $v=-\Theta y_-$ $dt\otimes d\Pp$-a.e., and hence agrees
with $\bar v$ by uniqueness of the closed-loop SDE.  The state
representation \eqref{eq:optstate} follows from
\cref{thm:feasible-pairs}.
\end{proof}

Under Assumption~\ref{ass:BPfiltration}, the optimal control also satisfies a forward--backward SDE with jumps.

\begin{corollary}\label{thm:LQFBSDE}
Suppose $d,k\ge1$ and Assumptions~\ref{ass:LQ-shift} and~\ref{ass:BPfiltration} hold.
For $\bar v\in\LP k$ with corresponding state $\bar y$, the control $\bar v$ is optimal if and only if there exists $(p,q,r)\in\Stwo d\times\LP d\times\LPnu d$ such that $(\bar y,\bar v,p,q,r)$ satisfies
\begin{equation}\label{eq:LQFBSDE}
\left\{
\begin{aligned}
d\bar y_t={}&(A_0\bar y_{t-}+B_0\bar v_t)\,dt
+(C_0\bar y_{t-}+D_0\bar v_t)\,dW_t\\
&+\int_{\Zz}[F_0(z)\bar y_{t-}+G_0(z)\bar v_t] \,\widetilde N(dt,dz),\\[2pt]
dp_t={}&-\Big[A_0^\top p_{t-}+C_0^\top q_t
+\int_{\Zz}F_0(z)^\top r_t(z)\,\nu(dz)
+Q_0\bar y_{t-}+S_0\bar v_t\Big]\,dt\\
&+q_t dW_t+\int_{\Zz}r_t(z)\,\widetilde N(dt,dz),\\[2pt]
0={}&R_0\bar v_t+S_0^\top\bar y_{t-}+B_0^\top p_{t-}+D_0^\top q_t
+\int_{\Zz}G_0(z)^\top r_t(z)\,\nu(dz),\\[2pt]
\bar y_0={}&\widehat U^\top\xi,\qquad p_T=H_0\bar y_T.
\end{aligned}
\right.
\end{equation}
For the unique optimal control \eqref{eq:feedback}, the adjoint processes are
\begin{equation}\label{eq:RiccatiAdjoint}
\begin{aligned}
\bar p_t&=P(t)\bar y_t,\\
\bar q_t&=P(t)\big(C_0-D_0\Theta(t)\big)\bar y_{t-},\\
\bar r_t(z)&=P(t)\big(F_0(z)-G_0(z)\Theta(t)\big)\bar y_{t-}.
\end{aligned}
\end{equation}
\end{corollary}
\begin{proof}
By \cref{thm:Riccati}, the LQ problem has a unique minimizer. Necessity follows from \cref{thm:PMP}(b) with $\mathbb V=\R^k$. Conversely, let $(\bar y,\bar v,p,q,r)$ satisfy \eqref{eq:LQFBSDE}. For $v\in\LP k$, set $\delta v=v-\bar v$. Expanding the quadratic cost and applying \cref{lem:FBduality} with $f=Q_0\bar y_-+S_0\bar v$ and $\chi=H_0\bar y_T$, the third equation of \eqref{eq:LQFBSDE} yields
\begin{equation*}
J_T(v)-J_T(\bar v)=J_{0,T}(0;\delta v)\ge0.
\end{equation*}
The inequality follows from \cref{lem:weight-shift} and Assumption~\ref{ass:LQ-shift}; uniqueness follows from \cref{thm:Riccati}.

For the feedback \eqref{eq:feedback}, define $(\bar p,\bar q,\bar r)$ by \eqref{eq:RiccatiAdjoint}. Write $P=P(t)$ and $\Theta=\Theta(t)$. The Riccati equation and $\mathcal R(P)\Theta=\mathcal M(P)^\top$ give
\[
\begin{aligned}
\dot P+P(A_0-B_0\Theta)
={}&-A_0^\top P-C_0^\top P(C_0-D_0\Theta)\\
&-\int_{\Zz}F_0(z)^\top P(F_0(z)-G_0(z)\Theta)\,\nu(dz)-Q_0+S_0\Theta.
\end{aligned}
\]
Applying It\^o's formula to $\bar p_t=P(t)\bar y_t$ and using the preceding identity gives the backward equation in \eqref{eq:LQFBSDE}. The third equation in \eqref{eq:LQFBSDE} follows from $\mathcal R(P)\Theta=\mathcal M(P)^\top$, since
\[
\begin{aligned}
&R_0\bar v_t+S_0^\top\bar y_{t-}+B_0^\top\bar p_{t-}+D_0^\top\bar q_t
+\int_{\Zz}G_0(z)^\top\bar r_t(z)\,\nu(dz)\\
&\qquad=\big[\mathcal M(P(t))^\top-\mathcal R(P(t))\Theta(t)\big]\bar y_{t-}=0.
\end{aligned}
\]
\end{proof}

The following example gives four choices of $Q,R,H$ satisfying Assumption~\ref{ass:LQ-shift}, including negative definite weights and $R_0=0$.

\begin{example}\label{ex:indefinite-feasible}
Let $\Zz=\{z_0\}$ with $\nu(\{z_0\})=1$, and take $a,b,\sigma_B,g\in\R$. Set
\[
\begin{gathered}
E=\begin{pmatrix}1&0\\0&0\end{pmatrix},\qquad
A=\begin{pmatrix}a&b\\1&0\end{pmatrix},\qquad
B=\binom{0}{-1},\\[3pt]
C=\begin{pmatrix}0&\sigma_B\\0&0\end{pmatrix},\qquad D=0,\qquad
F(z_0)=\begin{pmatrix}0&g\\0&0\end{pmatrix},\qquad G(z_0)=0.
\end{gathered}
\]
For $\xi=(\eta,0)^\top$, a direct calculation using \eqref{eq:augmented-consistency} gives
\[
\mathcal W_*=\{(s,t,s)^\top:s,t\in\R\},\qquad d=k=1.
\]
Choose $\widehat U=(1,0)^\top$, $\widehat V=(1,0,1)^\top$, and $\widehat Z=(0,1,0)^\top$.
By \cref{thm:feasible-pairs}, for every $v\in L^2_{\cP}(\R)$ the reduced state solves
\[
y_t=\eta+\int_0^t(ay_{s-}+bv_s)\,ds
+\int_0^t\sigma_B v_s\,dW_s
+\int_0^t\!\int_{\Zz}gv_s\,\tN(ds,dz),
\]
and all feasible triples are given by
\[
\begin{aligned}
&u=y_-,\quad x=\binom{y_-}{v}\quad\text{a.e.},\\[2pt]
&Y_t=\binom{y_t}{0}\quad(0\le t\le T)\ \text{a.s.}
\end{aligned}
\]
For $\lambda>0$ and $q,\rho,h_T\in\R$, let
\[
Q=\lambda\diag(q+1,\rho),\qquad R=-\lambda,\qquad
H=\lambda h_T I_2,\qquad \sigma^2=\sigma_B^2+g^2.
\]
By \eqref{eq:redweights} and \eqref{eq:QK}--\eqref{eq:HKWK}, direct calculation gives, for $K=\lambda\kappa$,
\[
\begin{aligned}
&(Q_0,S_0,R_0,H_0)=\lambda(q,0,\rho,h_T),\\
&(Q_K,S_K,R_K,H_K)=\lambda(q+2a\kappa,\kappa b,
\rho+\kappa\sigma^2,h_T-\kappa).
\end{aligned}
\]
The reduced cost is
\[
J_T(v)=\frac\lambda2\E\bigg[h_Ty_T^2+\int_0^T(qy_{t-}^2+\rho v_t^2)\,dt\bigg].
\]
By \eqref{eq:Schur-effective}, Assumption~\ref{ass:LQ-shift} holds if and only if some $\kappa\in\R$ satisfies
\begin{equation}\label{eq:example-shift-condition}
h_T\ge\kappa,\qquad \rho+\kappa\sigma^2>0,\qquad
q+2a\kappa-\frac{\kappa^2b^2}{\rho+\kappa\sigma^2}\ge0.
\end{equation}
The four choices in Table~\ref{tab:indefinite-weights} satisfy \eqref{eq:example-shift-condition} for every $T>0$. They give, respectively, indefinite $Q$, negative definite $Q$ and $R$, negative definite $H$, and $R_0=0$.

\begin{table}[!htbp]
\caption{Examples of indefinite LQ weights satisfying \eqref{eq:example-shift-condition}.}
\label{tab:indefinite-weights}
\centering\small
\setlength{\tabcolsep}{5pt}
\begin{tabular}{@{}c c c c c@{}}
\toprule
 & $(a,b,\sigma_B,g)$ & $(q,\rho,h_T,\kappa)$ & $Q$ & $H$\\
\midrule
(i) & $(\frac32,1,0,0)$ & $(-2,1,1,1)$ & $\lambda\diag(-1,1)$ & $\lambda I_2$\\
(ii) & $(\frac32,1,1,1)$ & $(-2,-1,1,1)$ & $-\lambda I_2$ & $\lambda I_2$\\
(iii) & $(-\frac12,1,0,0)$ & $(0,1,-1,-1)$ & $\lambda I_2$ & $-\lambda I_2$\\
(iv) & $(\frac12,1,1,0)$ & $(0,0,1,1)$ & $\lambda\diag(1,0)$ & $\lambda I_2$\\
\bottomrule
\end{tabular}
\end{table}

In each case, direct calculation gives $H_K=0$, $R_K=\lambda$, and
$Q_K-S_K^2/R_K=0$. Thus Assumption~\ref{ass:LQ-shift} holds with $\delta=\lambda$, and $P(t)\equiv\lambda\kappa$ solves \eqref{eq:DRE}. By \cref{lem:completion-squares},
\[
J_T(v)=\frac{\lambda\kappa}{2}\eta^2+
\frac\lambda2\E\int_0^T(v_t+\kappa y_{t-})^2\,dt.
\]
Hence $\bar v=-\kappa\bar y_-$, with optimal triple
\[
\begin{aligned}
&\bar u=\bar y_-,\quad\bar x=\binom{\bar y_-}{-\kappa\bar y_-}\quad\text{a.e.},\\[2pt]
&\bar Y_t=\binom{\bar y_t}{0}\quad(0\le t\le T)\ \text{a.s.}
\end{aligned}
\]
and optimal value $\lambda\kappa\eta^2/2$.
\end{example}

\end{document}